\documentclass[a4paper]{article}

\usepackage[utf8]{inputenc}
\usepackage[T1]{fontenc}
\usepackage{amsmath,amssymb,amsthm}
\usepackage{tikz}
\usetikzlibrary{automata,positioning,arrows.meta}
\tikzset{aut/.style={->,>=Stealth,shorten >=1pt,auto,semithick,every state/.style={minimum size=7mm,inner sep=1pt}}}
\usepackage{xcolor}

\usepackage[letterpaper, margin=1in]{geometry}

\usepackage{hyperref}
\usepackage{enumitem}
\providecommand{\doi}[1]{\href{https://doi.org/#1}{doi:#1}}

\newtheorem{theorem}{Theorem}[section]
\newtheorem{lemma}[theorem]{Lemma}
\newtheorem{proposition}[theorem]{Proposition}
\newtheorem{corollary}[theorem]{Corollary}

\theoremstyle{definition}
\newtheorem{definition}[theorem]{Definition}
\newtheorem{example}[theorem]{Example}
\theoremstyle{remark}
\newtheorem{remark}[theorem]{Remark}
\newtheorem{question}[theorem]{Open Problem}
\theoremstyle{plain}
\newtheorem*{theoremA}{Theorem A}
\newtheorem*{theoremB}{Theorem B}
\newtheorem*{theoremC}{Theorem C}
\newtheorem*{theoremD}{Theorem D}

\newcommand{\A}{\mathcal{A}}
\newcommand{\B}{\mathcal{B}}
\newcommand{\C}{\mathbb{C}}
\newcommand{\M}{\mathcal{M}}
\newcommand{\K}{\mathcal{K}}
\newcommand{\Syn}{\operatorname{Syn}}
\newcommand{\Rad}{\operatorname{Rad}}
\newcommand{\rk}{\operatorname{rk}}
\newcommand{\rt}{\operatorname{rt}}
\newcommand{\Cong}{\operatorname{Cong}}
\newcommand{\Sym}{\operatorname{Sym}}
\newcommand{\Aug}{\operatorname{Aug}}
\newcommand{\Ker}{\operatorname{ker}}
\DeclareMathOperator{\End}{End}
\DeclareMathOperator{\Hom}{Hom}
\DeclareMathOperator{\rank}{rank}

\newcommand{\id}{\operatorname{id}}

\title{On the structure of possible minimal counterexamples to the \v{C}ern\'y conjecture}

\author{Emanuele Rodaro\thanks{Dipartimento di Matematica, Politecnico di Milano, Italy. \texttt{emanuele.rodaro@polimi.it}}
\and Riccardo Venturi\thanks{Center for Mathematics and Applications (NOVA Math), NOVA School of Science and Technology, Universidade NOVA de Lisboa, Portugal. \texttt{r.venturi@campus.fct.unl.pt}}}
\date{\today}

\begin{document}
\maketitle

\begin{abstract}
We study the structure of a smallest possible counterexample to the \v{C}ern\'y conjecture, building on recent progress on the \emph{hereditariness problem}. Such an automaton is simple, quasi-simple or radical. Its transition monoid, taken modulo reset words (modulo its radical in the radical case), has a distinguished 0-minimal ideal, which is a completely 0-simple semigroup. We prove that the maximal subgroups of this ideal are nontrivial and act faithfully and primitively on the images of its idempotents. For strongly connected simple and quasi-simple automata, whenever such a group fixes a point, in particular when it is trivial, the \v{C}ern\'y bound holds without any minimality assumption. This also recovers the aperiodic case. For strongly connected simple automata in which every non-reset word has rank at least three, the shortest reset word has length at most $n(n-1)^2/12$, below the best known general bound. Finally, we show that above the coefficient $1/8$ the cubic problem for all synchronizing automata reduces to a specific class of simple automata of former rank two.
\end{abstract}

\noindent\textbf{2020 Mathematics Subject Classification.} 68Q70, 68Q45, 20M30, 20M35, 16D60.

\smallskip
\noindent\textbf{Keywords.} \v{C}ern\'y conjecture, synchronizing automata, completely $0$-simple semigroups, primitive permutation groups, Wedderburn--Artin decomposition, cyclotomic representations.

\section{Introduction}

A deterministic finite automaton $\A=(Q,\Sigma,\delta)$ is \emph{synchronizing} if some
word, called a \emph{reset word}, maps all the states to a single state.  The
\v{C}ern\'y conjecture \cite{Cerny64} states that every synchronizing automaton with $n$
states has a reset word of length at most $(n-1)^2$; it is one of the oldest open
problems in the theory of finite automata.  The best known general upper bounds are
cubic: the Pin--Frankl bound has leading coefficient $1/6$ \cite{Frankl82,Pin83},
Szyku{\l}a lowered it to about $0.1664$ \cite{Szykula18}, and Shitov obtained
$cn^3+o(n^3)$ with $c\le0.1654$ \cite{Shitov19}, which is still the best
asymptotic bound \cite{VolkovList}.  Several authors have studied the conjecture with
algebraic and representation-theoretic tools, see for instance
\cite{AMSV09,ArnoldSteinberg06,BBP11,Dubuc98,Steinberg10,Steinberg11} and the surveys
\cite{KariVolkov21,Volkov22}, and the present paper follows this line.

Let us recall the setting of \cite{AR16}.  Let $M(\A)$ be the transition monoid of $\A$
and let $\Syn(\A)\unlhd M(\A)$ be the ideal of reset transformations.  The Rees quotient
$\A^\star=M(\A)/\Syn(\A)$ is the finite monoid obtained by collapsing all reset words to
a zero.  Words act on the right on the vector space $\mathbb C^Q$ with basis
$\{\delta_q\}_{q\in Q}$.  This action preserves the sum of the coordinates, hence it
preserves the hyperplane
\[
V=\Aug_{\mathbb C}(Q)=\Bigl\{\textstyle\sum_q c_q\delta_q:\sum_q c_q=0\Bigr\}.
\]
This is the \emph{augmentation module}; it has dimension $n-1$ and is spanned by the
differences $\delta_p-\delta_q$.  A word acts as zero on $V$ if and only if it is a reset
word, and $\A^\star$ acts faithfully on $V$ (Lemma~\ref{lem:zeroaction}).  The \emph{synchronized algebra} is the
$\mathbb C$-algebra $R(\A)=\langle\A^\star\rangle_{\mathbb C}\le\End_{\mathbb C}(V)$
spanned by this action.

If the \v{C}ern\'y conjecture fails, then a counterexample with the minimum number of
states is \emph{simple}, \emph{quasi-simple} or \emph{radical}.  This is the
hereditariness reduction of \cite[Theorem~7.20]{RV25}.  We use a slightly different
definition of radical automaton (Subsection~\ref{ssec:vertical}), and we check the
reduction for it in Lemma~\ref{lem:minimum-counterexample-residual}.

In this paper we study what such a counterexample looks like.  In each of the three cases
a Rees quotient of the transition monoid has a distinguished nonzero $0$-minimal ideal,
which we call the \emph{residual core} and usually denote by $\mathcal K$.  We use it for
three purposes: to treat automata whose core has a local group with a fixed point, to describe
a minimum-state counterexample, and to bound the length of the shortest reset word.

The residual core is completely $0$-simple.  For a nonzero idempotent $e\in\K$, the set
$G_e:=e\K e\setminus\{0\}$ is a group with identity $e$, namely the maximal subgroup of
$\K$ at $e$; we call it the \emph{local group} at $e$.  Every element of $G_e$ restricts
to a permutation of the image $Qe$, and in this way $G_e$ acts faithfully on $Qe$
(Lemma~\ref{lem:local-permutation-action} and
Proposition~\ref{prop:primitive-local-action}).  The first result does not require any minimality assumption:

\begin{theoremA}
Let $\A$ be a strongly connected synchronizing automaton such that $\A^\star$ has a unique nonzero $0$-minimal ideal $\K$, with $\K^2\ne0$.  If, for some nonzero idempotent $e\in\K$, the local group $G_e$ fixes a point of $Qe$, then $\A$ satisfies the \v{C}ern\'y conjecture.
\end{theoremA}

This is Theorem~\ref{thm:trivial-unique-core}; its hypothesis concerns only the core, not the whole transition monoid.  The lifting
argument behind Theorem~A also reproves the aperiodic case (Corollary~\ref{cor:aperiodic-automata}).  The
second result describes the structure shared by the three residual cases.

\begin{theoremB}
Let $\A$ be a counterexample with the minimum number of states.  Then $\A$ is simple, quasi-simple or radical.  If $\K$ is its residual core, then for every $0\ne e=e^2\in\K$ the group $G_e=e\K e\setminus\{0\}$ is nontrivial and acts faithfully and primitively on $Qe$.
\end{theoremB}

This is Theorem~\ref{thm:primitive-residual-cores}.  We say that $\A$ is \emph{irreducible}
if $V$ is a simple $R(\A)$-module, that is, by Burnside's theorem, if
$R(\A)=\End_{\mathbb C}(V)$ (Definition~\ref{def:irreducible}); this is a condition on the
representation, not on the lattice of congruences.  If $R(\A)$ is simple, then a
minimum-state counterexample $\A$ is simple and irreducible, and its local action is
$2$-transitive (Corollary~\ref{cor:simplealg-refinement}).

In the simple case we pass to the linear span $B$ of the residual core, a two-sided ideal
of $R(\A)$, and to its image $R_{\K}$ in $R(\A)/\operatorname{Jac}(R(\A))$, which we call
the \emph{core head}.  It is semisimple, so $R_{\K}\simeq\prod_i\mathbb M_{m_i}(\mathbb C)$,
and each factor detects reset words on its own.  A \emph{core idempotent}, that is, a
nonzero idempotent of $\K$, has some matrix rank $d_i$ in the $i$-th factor.  We build a
reset word in steps: each step annihilates one element of the core and lowers the matrix
rank in a fixed factor by at least $d_i$.  Counting dimensions on $V$ bounds the number of
steps in terms of $n$ and of the \emph{former rank} of $\A$ \cite{Rodaro19},
$$r=r(\mathcal{A}):=\min\{\rk(w):w\notin\Syn(\A)\}.$$
Let $D(2,r,n)$ be the maximum size of a family of $r$-subsets of an $n$-set in which two
distinct members share at most one point.  Each step costs at most $D(2,r,n)$ letters, and
we obtain the following bound.

\begin{theoremC}
Let $\A$ be a strongly connected simple synchronizing automaton with $n$ states and former rank $r$. Then 
$$\rt(\A)\le \frac{n(n-1)^2}{r(r-1)^2}.$$
\end{theoremC}

This is Theorem~\ref{thm:simple-former-rank-bound}.  More precisely, if
$h:=\dim_{\mathbb C}(V\operatorname{Jac}(R(\A)))$, the proof gives
\[
\rt(\A)\le\Bigl\lfloor\frac{n-1-h}{r-1}\Bigr\rfloor D(2,r,n),
\]
so the Jacobson radical can only help; for $r\ge3$ we obtain $\rt(\A)\le n(n-1)^2/12$.
For comparison, \cite[Theorem~5]{Rodaro19} proves $\rt(\A)\le(n-1)D(2,r,n)$ for every
semisimple synchronizing automaton of former rank $r$, which gives the coefficient $1/6$
for $r=3$.

For $r=2$ the core head is a single matrix algebra $\mathbb M_d(\mathbb C)$ with
$d=n-1-h$, the residual local groups are trivial or $C_2$, and the same argument gives
$\rt(\A)\le d\binom n2$, a partial answer, for simple automata, to
\cite[Open Problem~2]{Rodaro19}.  Such an automaton is irreducible if and only if $h=0$,
and then $R(\A)=\mathbb{M}_{n-1}(\mathbb C)$.  We denote by $\mathcal E_2$ the class of
strongly connected simple automata of former rank $2$ whose residual local groups are
$C_2$; not all of them are irreducible (Remark~\ref{rem:E2-not-irreducible}).

The quasi-simple and the radical cases are treated differently.  Let $\sigma$ be the
monolith: a reset word of $\A/\sigma$ maps $Q$ into a single $\sigma$-class, and it
remains to synchronize inside this class.  The \emph{fibre estimates} proved below show
that this costs at most $(1/8+o(1))n^3$.  In the radical case the same argument first
gives a word of rank at most $\sqrt n$, and a further suffix of length $O(n^{5/2})$ then
resets the automaton.  Hence neither case contributes a cubic coefficient larger than
$1/8$.  To state this, for a class $\mathcal C$ of synchronizing automata we put
\[
c(\mathcal C):=
\limsup_{n\to\infty}\frac1{n^3}
\sup\{\rt(\A):|Q|=n,\ \A\in\mathcal C\}.
\]
We write $c_{\rm all}$ for the coefficient of the class of all synchronizing automata,
and $c_{\mathcal E_2}:=c(\mathcal E_2)$.

\begin{theoremD}
One has
\[
c_{\rm all}\le\max\left\{c_{\mathcal E_2},\frac18\right\}.
\]
\end{theoremD}

This is Theorem~\ref{thm:cubic-rank-two-reduction}.  Since $1/8<0.1654$, any improvement of Shitov's coefficient on $\mathcal E_2$ gives a
smaller general cubic coefficient; in other words, above $1/8$ the cubic problem reduces
to strongly connected simple automata of former rank $2$ with residual local group $C_2$.
By Corollary~\ref{cor:E2-defect-bound} it is enough to consider the members of
$\mathcal E_2$ with
\[
\dim_{\mathbb C}\bigl(V/V\operatorname{Jac}(R(\A))\bigr)>(n-1)/4.
\]
The class $\mathcal E_2$ contains all the known automata with $n\ge3$ states and reset threshold $(n-1)^2$ (Remark~\ref{rem:critical-E2}).

For a nontrivial local group, the core head is simple if and only if the local action is
$2$-transitive; otherwise we obtain reset bounds in terms of its blocks.  When the local
group has nontrivial centre, it is cyclic of prime order, the rational core head is a
matrix algebra over a cyclotomic field, and an incidence argument bounds the number of
images of the core.

A word on terminology.  Semisimplicity of $\A$ in the sense of \cite{AR16,RV25} is a
property of the monoid $\A^\star$, and it is strictly weaker than the semisimplicity of
$R(\A)$: a simple automaton always has the first property but may fail the second
(Example~\ref{ex:simple-not-algebra-ss}, from the family of \cite[Example~4.7]{Venturi26}).
The two notions are sometimes identified in \cite{RV25}; this is why we work with the
core head rather than with a Wedderburn--Artin decomposition of $R(\A)$.  The
corrections to \cite{RV25} are collected in Remark~\ref{rem:errata-RV25}.

The paper is organized as follows.  Section~\ref{sec:prelim} fixes the algebraic setting,
and Section~\ref{sec:primitivecores} constructs the residual core and proves the lifting
results for local groups with a fixed point.  Sections~\ref{ssec:simple-core-head}
and~\ref{sec:simple-metric} study the core head of a simple automaton and derive the reset
bounds.  Section~\ref{sec:cyclotomic} treats cyclic local groups, Section~\ref{sec:cubic}
contains the cubic reduction, and Section~\ref{sec:conclusion} discusses what remains open
for a minimum-state counterexample.

\section{The algebraic setting}\label{sec:prelim}

\subsection{Synchronizing automata}
Throughout the paper, $\A=(Q,\Sigma,\delta)$ has
$n:=|Q|\ge2$ states.  One-state quotients are allowed and have reset threshold zero.
The automaton acts on the \emph{right}: we write $q\cdot u$ for $\delta(q,u)$ and
$F\cdot u:=\{q\cdot u:q\in F\}$ for $F\subseteq Q$ and $u\in\Sigma$.  We extend the
action to $\Sigma^*$ by composition.  The map $\Sigma^*\to\operatorname{End}(Q)$,
$u\mapsto\delta(-,u)$, is a morphism of monoids, and its image is the \emph{transition
monoid} $M(\A)$.  We often use the same letter for a word and its image in $M(\A)$. The \emph{rank} of $u$ is $\rk(u):=|Q\cdot u|$ and its \emph{kernel} is the equivalence relation $\Ker(u):=\{(p,q):p\cdot u=q\cdot u\}$. The automaton is \emph{synchronizing} if $\rk(w)=1$ for some $w$. The set $\Syn(\A)$ of reset transformations is the minimal ideal of $M(\A)$.  Its
inverse image in $\Sigma^*$ is a two-sided ideal and a regular language \cite{Volkov08}.  We also write $\Syn(\A)$ for this inverse image when discussing words and their
lengths.  The \emph{reset threshold} of $\A$ is $\rt(\A):=\min\{|w|:w\in\Syn(\A)\}$. The automaton is \emph{strongly connected} if for all $p,q\in Q$ there is $u$ with $p\cdot u=q$. It suffices to prove the \v{C}ern\'y conjecture for strongly connected automata \cite[Proposition~2.1]{RV25}.

A \emph{congruence} $\sigma\in\Cong(\A)$ is an equivalence relation on $Q$ such that $p\,\sigma\,q$ implies $(p\cdot u)\,\sigma\,(q\cdot u)$ for all $u\in\Sigma^*$.  The quotient $\A/\sigma$ is again a DFA, and it is synchronizing if $\A$ is. The set $\Cong(\A)$ is a finite lattice with bottom $\Delta_Q$ and top $\nabla_Q$.
We regard the reset language of $\A/\sigma$ both as a set of words over $\Sigma$ and as a
subset of $M(\A)$:
\[
\Syn(\A/\sigma)
=\{u\in M(\A):Q\cdot u\text{ is contained in one }\sigma\text{-class}\}.
\]

A congruence is an \emph{atom} if it is nontrivial and minimal with respect to inclusion among the nontrivial congruences.  An atom is said to be a
\emph{monolith} if it is the only atom, equivalently a least nontrivial congruence.
The automaton is \emph{simple} if $\Cong(\A)=\{\Delta_Q,\nabla_Q\}$ \cite{Thierrin70}: for instance, the \v{C}ern\'y automata are simple \cite[Proposition~3.12]{Venturi26}. Following \cite{RV25}, for $\sigma\in\Cong(\A)$ one defines the
\emph{$\sigma$-saturated ideal} $I(\sigma):=\{u\in M(\A):\Ker(u)\supseteq\sigma\}$, a two-sided ideal of the transition monoid $M(\A)$, consisting of the transformations
that are constant on every $\sigma$-class.  We call $\A$ \emph{quasi-simple} if $\A$ is
not simple, $\Cong(\A)$ has a monolith $\sigma$, and $I(\sigma)=\Syn(\A)$. We ask $\A$ to be non-simple only to avoid an overlap: for a simple automaton, $\nabla_Q$ is the monolith and $I(\nabla_Q)=\Syn(\A)$ holds trivially.

The following observation, which we use repeatedly, is the mechanism that lifts
synchronization from a quotient.

\begin{lemma}
\label{lem:quotient-fibre-product}
For every $\sigma\in\Cong(\A)$, $\Syn(\A/\sigma)I(\sigma)\subseteq\Syn(\A)$. Equivalently, if $u$ maps $Q$ into one $\sigma$-class and $v$ is constant on every $\sigma$-class, then $uv$ resets $\A$.
\end{lemma}
\begin{proof}
This is \cite[Lemma~5.4]{RV25}.  The set $Qu$ is contained in one $\sigma$-class, and $v$ maps that class to a single state.  Thus $|Q\cdot uv|=1$.
\end{proof}

\subsection{Finite-semigroup and permutation-group dictionary}\label{ssec:dictionary}
An ideal of a finite monoid $M$ is a nonempty subset $J$ satisfying
$MJM\subseteq J$. We write $J \unlhd M$ to indicate that $J$ is an ideal of $M$.  If $N\unlhd M$, we define the \emph{Rees quotient of $M$ over $N$} as the semigroup $M/N:= (M \setminus N)\cup \{0\}$ where the operation in $M\setminus N$ is the same as in $M$ and $x0 = 0x = 0$ for every $x\in M/N$.  Thus every nonzero element of $M/N$ has a unique
representative in $M\setminus N$.

For a monoid with zero, a nonzero ideal is \emph{$0$-minimal} if it contains
no proper nonzero ideal.  An ideal $J$ is \emph{nilpotent} if $J^m=\{0\}$
for some $m$.  A finite monoid has a largest nilpotent ideal, namely the
union of all its nilpotent ideals. We denote it by $\Rad(M)$.
We use Green's relations in the following form:
\[
x\,\mathcal R\,y\iff xM^1=yM^1,
\qquad
x\,\mathcal L\,y\iff M^1x=M^1y,
\qquad
\mathcal H=\mathcal R\cap\mathcal L,
\]
and $x\,\mathcal J\,y$ if $M^1xM^1=M^1yM^1$.  Finite semigroups are
\emph{stable}: if $x\mathrel{\mathcal J}xy$, then
$x\mathrel{\mathcal R}xy$, and dually $x\mathrel{\mathcal J}yx \Rightarrow x\mathrel{\mathcal L}yx$.  Indeed, write $x=axyb$ with $a,b\in M^1$.  Then $x=a^kx(yb)^k$ for every $k$.  Choose $k\ge1$ with $(yb)^k$ idempotent.  Then $x(yb)^k=a^kx(yb)^{2k}=a^kx(yb)^k=x$, so $x=xy\cdot b(yb)^{k-1}\in xyM^1$, and $xy\in xM^1$.

A semigroup $K$ with zero is \emph{$0$-simple} if $K^2\ne0$ and its only ideals are $\{0\}$
and $K$.  For finite semigroups this is the same as being \emph{completely $0$-simple}, and
by the Rees--Suschkewitsch theorem \cite[Section~3.2 and Theorem~3.2.3]{Howie95} a finite
completely $0$-simple semigroup is isomorphic to a Rees matrix semigroup $\M^0(G;R,L;P) =(R\times G\times L)\cup\{0\}$, where $G$ is a finite group and $P=(P_{\lambda i})\in(G\cup\{0\})^{L\times R}$
has no zero row or column.  Multiplication is
\[
(i,g,\lambda)(j,h,\mu)
=
\begin{cases}
(i,gP_{\lambda j}h,\mu),&P_{\lambda j}\ne0,\\
0,&P_{\lambda j}=0.
\end{cases}
\]
The $\mathcal R$-classes are indexed by $R$, the $\mathcal L$-classes by
$L$, and every nonzero $\mathcal H$-class has cardinality $|G|$.  If $P_{\lambda i}\ne0$, then
$e=(i,P_{\lambda i}^{-1},\lambda)$ is a nonzero idempotent and
$e\M^0(G;R,L;P)e\setminus\{0\}$ is a group isomorphic to $G$.

We shall use the following fact on finite semigroups: a nonzero $0$-minimal
ideal $K$ with $K^2\ne0$ is completely $0$-simple.  Indeed, $K\setminus\{0\}$ is a $\mathcal J$-class and $K$ is its principal factor, which is $0$-simple because $K^2\ne0$ \cite[Theorem~3.1.6]{Howie95}.  Conversely, a completely $0$-simple ideal of a monoid with zero is $0$-minimal, because an ideal of the monoid contained in it is an ideal of it.

For a group $G$ acting on a finite set $F$, a nonempty subset
$C\subseteq F$ is a \emph{block} if, for every $g\in G$, either
$Cg=C$ or $Cg\cap C=\varnothing$.  A transitive action is
\emph{primitive} if its only blocks are the singletons and $F$.  For primitive groups and
synchronization see for instance \cite{AraujoCameronPrimitiveSync}.  An action
is \emph{regular} if it is transitive and every point stabilizer is trivial.
If $H\unlhd G$, then the $H$-orbits form a block system for every transitive
action of $G$.

\subsection{The synchronized algebra}\label{ssec:synchalg}
Let $\A^{\star}:=M(\A)/\Syn(\A)$ be the Rees quotient, a finite monoid with zero $0=\Syn(\A)$.  For a field $\mathbb K$ of characteristic zero and a nonempty finite set $X$, put
\[
\Aug_{\mathbb K}(X)
:=
\left\{\sum_{x\in X}c_x\delta_x\in\mathbb K^X:
\sum_{x\in X}c_x=0\right\}.
\]
The right action of $M(\A)$ on $\mathbb K^Q$ preserves the sum of the coefficients, and hence preserves $V:=\Aug_{\mathbb C}(Q)$.
Thus
\[
(\delta_p-\delta_q)\cdot u
=
\delta_{p\cdot u}-\delta_{q\cdot u}
\qquad(p,q\in Q,\ u\in M(\A)),
\]
and the action induces a representation $
\varphi:\A^{\star}\rightarrow\End_{\mathbb C}(V)
\simeq \mathbb{M}_{n-1}(\mathbb C)$.

The following fact is shown in \cite{AR16}; we include the short proof.

\begin{lemma}\label{lem:zeroaction}
A word $w\in\Sigma^*$ acts as $0$ on $V$ if and only if $w\in\Syn(\A)$. Moreover, the induced representation $\varphi:\A^\star\to\End_{\mathbb C}(V)$ is faithful.
\end{lemma}
\begin{proof}
A word acts as $0$ on $V$ if and only if $\delta_{pw}=\delta_{qw}$ for all $p,q$, that is, if and only if it is reset.  Let $u\ne v$ be non-reset transformations acting in the same way on $V$, and choose $p$ with $pu\ne pv$.  For every $q$ we have $\delta_{pu}+\delta_{qv}=\delta_{qu}+\delta_{pv}$, which forces $qu=pu$.  So $u$ is constant, a contradiction.
\end{proof}

By a slight abuse of notation, we identify $\A^{\star}$ with $\varphi(\A^{\star})$ and set
\[
R_{\mathbb Q}(\A):=\langle\A^{\star}\rangle_{\mathbb Q}
\le\End_{\mathbb Q}(\Aug_{\mathbb Q}(Q)),
\qquad
R(\A):=\langle\A^{\star}\rangle_{\C}
\le\End_{\C}(V).
\]
These are the rational and complex \emph{synchronized algebras} of $\A$,
respectively.  The generating transformations have integral matrices in the natural bases, and
scalar extension implies that $R_{\mathbb Q}(\A)\otimes_{\mathbb Q}\mathbb C\simeq R(\A)$. The complex algebra is the one introduced in \cite{AR16}.  The largest
nilpotent ideal of $\A^\star$ is $\Rad(\A^\star)=\operatorname{Jac}(R(\A))\cap\A^\star$,
where $\operatorname{Jac}$ denotes the Jacobson radical.  Indeed, $\operatorname{Jac}(R(\A))\cap\A^\star$ is a nilpotent ideal of $\A^\star$, because $\A^\star$ acts faithfully on $V$.  Conversely, a nilpotent ideal of $\A^\star$ spans a nilpotent ideal of $R(\A)$, which is contained in $\operatorname{Jac}(R(\A))$.  If
$\theta:M(\A)\to\A^\star$ is the Rees morphism, we use $\Rad(\A):=\theta^{-1}(\Rad(\A^\star))$ for its inverse image in the transition monoid.  Thus $\Syn(\A)\subseteq\Rad(\A)$.  We say that $\A$ is \emph{semisimple} in the sense
of \cite{AR16,RV25} if $\Rad(\A^\star)=\{0\}$, equivalently, if $\Rad(\A)=\Syn(\A)$.  This
is a property of the monoid $\A^\star$.  It is not equivalent to the semisimplicity of
$R(\A)$, see Subsection~\ref{ssec:two-semisimplicity}.  When
$\operatorname{Jac}(R(\A))=0$, the Wedderburn--Artin theorem \cite[Chapter~1, \S3]{Lam91} implies that $R(\A)\;\simeq\; R_1\times\cdots\times R_k$, $R_i\simeq \mathbb M_{m_i}(\C)$. We say that $\A$ \emph{has simple algebra} if $R(\A)$ is a simple algebra, in which
case $R(\A)\simeq \mathbb M_d(\C)$ for some $d$.

\begin{definition}\label{def:irreducible}
A synchronizing automaton $\A$ is \emph{irreducible} if $V=\Aug_{\mathbb C}(Q)$ is a simple $R(\A)$-module.  By Burnside's theorem,
\[
\A\text{ irreducible}
\quad\Longleftrightarrow\quad
R(\A)=\End_{\mathbb C}(V)\simeq \mathbb{M}_{n-1}(\mathbb C).
\]
See also \cite{Rystsov15,Venturi26}.
\end{definition}

We shall use the following facts.

\begin{proposition}
\label{prop:background}
Let $\A$ be a synchronizing automaton.
\begin{enumerate}[label=(\roman*)]
\item \textup{(\cite{AR16}; \cite[Propositions~2.2 and~7.10]{RV25})} If $\A$ is simple or quasi-simple, then $\A$ is semisimple.

\item \textup{(\cite[Theorem~7.14]{RV25})} If $\A$ is simple or quasi-simple, then $\A^\star$ has a unique nonzero $0$-minimal ideal. Consequently, every nonzero two-sided ideal of $\A^\star$ contains it.

\item \textup{(\cite[proof of Theorem~7.19]{RV25})} Let $\A$ be strongly connected and assume that every proper quotient of $\A$ satisfies the \v{C}ern\'y conjecture. If $\A$ is semisimple and is neither simple nor quasi-simple, then $\rt(\A)\le(n-1)^2$.

\item \textup{(\cite[Proposition~3.1]{RV25})} Let $\A$ be strongly connected and let $\sigma\ne\Delta_Q$ be a congruence having a class of size one or two.  If $\A/\sigma$ satisfies the \v{C}ern\'y conjecture, then so does $\A$.

\item \textup{(\cite[Lemma~7.5]{RV25})} Let $\A$ be non-semisimple, and let $I_1,I_2$ be distinct nonzero $0$-minimal ideals of $M(\A)/\Rad(\A)$.  Then at least one of the congruences $\rho(I_1),\rho(I_2)$ of Subsection~\ref{ssec:vertical} is nontrivial.
\end{enumerate}
\end{proposition}

\subsection{Two notions of semisimplicity}\label{ssec:two-semisimplicity}

We distinguish the conditions:
\begin{align*}
\text{(SS1)}&\quad \Rad(\A^\star)=\{0\},&
\text{(SS2)}&\quad \operatorname{Jac}(R(\A))=0.
\end{align*}
The term \emph{semisimple automaton} refers to (SS1), as in \cite{AR16,RV25}.
When (SS2) is intended we say that the \emph{synchronized algebra is semisimple}.

Condition (SS2) implies (SS1), because $\Rad(\A^\star)=\operatorname{Jac}(R(\A))\cap\A^\star$
(Subsection~\ref{ssec:synchalg}).  The following example shows that the converse fails even for strongly connected simple synchronizing automata.

\begin{example}[A circular fold]\label{ex:simple-not-algebra-ss}
Consider the four-state member of the family in \cite[Example~4.7]{Venturi26}.  The
states are $Q=\{0,1,2,3\}$, $a$ is the cycle $(0123)$, and $b$ fixes $0$ and $1$ and maps
$2\mapsto1$, $3\mapsto0$.
\begin{center}
\begin{tikzpicture}[aut]
\node[state] (q0) {$0$};
\node[state] (q1) [right=2.4cm of q0] {$1$};
\node[state] (q2) [below=2cm of q1] {$2$};
\node[state] (q3) [below=2cm of q0] {$3$};
\path (q0) edge node {$a$} (q1)
      (q1) edge [bend left=20] node {$a$} (q2)
      (q2) edge [bend left=20] node {$b$} (q1)
      (q2) edge node {$a$} (q3)
      (q3) edge node {$a,b$} (q0)
      (q0) edge [loop above] node {$b$} (q0)
      (q1) edge [loop above] node {$b$} (q1);
\end{tikzpicture}
\end{center}
It is strongly connected because $a$ is a cycle, and $bab$ is reset.  The only proper
nontrivial equivalence relation invariant under this cycle is
$\{\{0,2\},\{1,3\}\}$, which $b$ does not preserve.  Thus the automaton is simple,
and (SS1) follows from Proposition~\ref{prop:background}(i).

We now show that (SS2) fails.  It is not enough to show that $V$ is reducible.  In the basis $v_i=\delta_i-\delta_3$ ($0\le i\le2$), the matrices of $a$ and $b$,
acting on row vectors, are
\[
A=\begin{pmatrix}-1&1&0\\-1&0&1\\-1&0&0\end{pmatrix},\qquad
B=\begin{pmatrix}0&0&0\\-1&1&0\\-1&1&0\end{pmatrix}.
\]
Put $t=(1,-1,1)$.  The line $T=\mathbb Ct$ is invariant, since $tA=-t$ and $tB=0$.  The nonzero
element
\[
X=2AB+2BA-I-2A-A^2
 =\begin{pmatrix}-1&1&-1\\0&0&0\\1&-1&1\end{pmatrix}\in R(\A)
\]
satisfies $VX\subseteq T$ and $TX=0$.  Since $T$ is invariant, every element of the ideal $R(\A)XR(\A)$ maps $V$ into $T$ and
annihilates $T$.  Thus this ideal is nonzero and has square zero, so it is contained in
the Jacobson radical.
Consequently $\operatorname{Jac}(R(\A))\ne0$.
\end{example}

Simplicity of the automaton must also be distinguished from simplicity of the algebra
and from irreducibility.  A simple synchronized algebra acts on $V$ as a direct sum of
copies of its simple module, and for a strongly connected simple automaton there is only
one copy (Corollary~\ref{cor:simple-simplealg-fullmatrix}).  On the other hand, let $p\ge3$ be a prime, let $Q=\mathbb Z/p\mathbb Z$, and let $\A_p$ be the automaton on
$Q$ with alphabet $\{a,c\}$, where $x\cdot a=x+1$ and $x\cdot c=0$ for every $x\in Q$.

\begin{lemma}\label{ex:simple-nonsimple-algebra-cyclic}
The automaton $\A_p$ is strongly connected, synchronizing and simple, and $R(\A_p)\simeq\mathbb C^{\,p-1}$.  In particular a simple automaton need not have simple synchronized algebra.
\end{lemma}
\begin{proof}
Since $a$ is a $p$-cycle, $\A_p$ is strongly connected, and $c$ is a reset letter.
Let $\theta\in\Cong(\A_p)$ be nontrivial and choose $x\ne y$ with $x\mathrel\theta y$.
Applying a power of $a$ we obtain $0\mathrel\theta d$ with $d=y-x\ne0$, and then
$t\mathrel\theta t+d$ for every $t\in Q$.  Since $p$ is prime, $d$ generates the additive group.  Hence $\theta=\nabla_Q$, and
$\A_p$ is simple.  Every word containing $c$ is reset, and the non-reset transformations
are $1,a,\ldots,a^{p-1}$.  Hence $\A_p^\star\simeq C_p^0$ and $R(\A_p)=\mathbb C[a|_V]$.
The regular module $\mathbb C^Q$ is the sum of the characters $\chi_j(a)=\zeta_p^j$,
$0\le j<p$, and $V$ is the sum of those with $j\ne0$.  So $a|_V$ has the $p-1$ distinct
eigenvalues $\zeta_p,\ldots,\zeta_p^{p-1}$, and
$$R(\A_p)\simeq\frac{\mathbb C[X]}{\prod_{j=1}^{p-1}(X-\zeta_p^j)}\simeq\mathbb C^{p-1}.$$
\end{proof}

\begin{remark}[Errata to \cite{RV25}]\label{rem:errata-RV25}

We correct two statements of \cite{RV25}.
\begin{enumerate}[label=\textup{(\roman*)}]
\item Section~2 of \cite{RV25} states that the Wedderburn--Artin theorem applies to
$R(\A)$ whenever $\A$ is semisimple.  This needs (SS2), and
Example~\ref{ex:simple-not-algebra-ss} shows that (SS1) is not enough.  The proofs of the reduction theorems of \cite{RV25} do not use this decomposition.
They only use the monoid $\A^\star$ and the Galois connection between ideals and
congruences.
\item The non-vanishing part of \cite[Proposition~7.6]{RV25} does not hold with the
definition of radical automaton given there. See Example~\ref{ex:radical-zero-fibre}.
It holds if the radical congruence is replaced by the monolith in that definition, as
we do in this paper.  The reduction theorems of \cite{RV25} then hold with the same
proofs, see Lemma~\ref{lem:radical-core} and
Proposition~\ref{prop:functional-hereditariness}.
\end{enumerate}
\end{remark}

\subsection{Ideals, congruences, and vertical modules}\label{ssec:vertical}
For a two-sided ideal $J\unlhd M(\A)$, put $\rho(J):=\bigcap_{u\in J}\Ker(u)$. Then $\rho(J)\in\Cong(\A)$ \cite[Lemma~5.1]{RV25}.  The maps $J\mapsto\rho(J)$ and $\sigma\mapsto I(\sigma)$
form the antitone Galois connection of \cite[Proposition~5.6]{RV25}: $J\subseteq I(\rho(J))$
and $\sigma\subseteq\rho(I(\sigma))$. We use the same notation for ideals of a Rees quotient, taking the inverse
image in $M(\A)$ before applying $\rho$.

We retain the notation $\Rad(\A)$ introduced above for the inverse image
in $M(\A)$ of $\Rad(\A^\star)$. We say that $\A$ is \emph{radical} if it is non-semisimple, it has a monolith $\sigma$, and
$\Rad(\A)\ne\Rad(\A/\sigma)$, where both ideals are viewed as sets of words over the
common alphabet.  In \cite[Definition~7.1]{RV25} the radical congruence $\rho(\Rad(\A))$, which contains
$\sigma$, is used in place of the monolith.  The two definitions are not equivalent (Example~\ref{ex:radical-zero-fibre}, Remark~\ref{rem:errata-RV25}).

For $\sigma\in\Cong(\A)$ define the \emph{vertical module}
\[
U_{\sigma,\mathbb K}:=
\left\langle\delta_p-\delta_q:p\,\sigma\,q\right\rangle_{\mathbb K}
\le \Aug_{\mathbb K}(Q),
\]
where $\mathbb K$ is either $\mathbb C$ or $\mathbb Q$. We abbreviate
$U_\sigma:=U_{\sigma,\mathbb C}$.  The natural linear map $\mathbb K^Q\rightarrow\mathbb K^{Q/\sigma}$, given by
$\delta_p\mapsto\delta_{[p]_\sigma}$, restricts to a surjective map
$\Pi_\sigma:\Aug_{\mathbb K}(Q)\to\Aug_{\mathbb K}(Q/\sigma)$, whose kernel is $U_{\sigma,\mathbb K}$.  Hence, if $s=|Q/\sigma|$, then
$\dim_{\mathbb K}U_{\sigma,\mathbb K}=(n-1)-(s-1)=n-s$.

\begin{lemma}\label{lem:vertical-module}
Let $\sigma\in\Cong(\A)$, let $p,q\in Q$, and let $u\in M(\A)$. Then
\[
\delta_p-\delta_q\in U_{\sigma,\mathbb K}
\quad\Longleftrightarrow\quad
p\,\sigma\,q,
\qquad
U_\sigma u=0\quad\Longleftrightarrow\quad u\in I(\sigma).
\]
Consequently, if $N\unlhd M(\A)$ satisfies $N\subseteq I(\sigma)$, the action of $M(\A)$ on $U_\sigma$ factors through the Rees quotient $M(\A)/N$.
\end{lemma}
\begin{proof}
Since $\ker\Pi_\sigma=U_{\sigma,\mathbb K}$,
\[
\delta_p-\delta_q\in U_{\sigma,\mathbb K}
\quad\Longleftrightarrow\quad
\delta_{[p]_\sigma}-\delta_{[q]_\sigma}=0
\quad\Longleftrightarrow\quad
p\,\sigma\,q.
\]
The equality $U_\sigma u=0$ means $\delta_{p\cdot u}-\delta_{q\cdot u}=0$ for every $p\,\sigma\,q$, and hence $p\cdot u=q\cdot u$ for every such pair.
This is equivalent to $\sigma\subseteq\Ker(u)$.
\end{proof}

\section{Residual cores and quadratic lifting}\label{sec:primitivecores}

Unless stated otherwise, in this section $\A=(Q,\Sigma,\delta)$ is a strongly connected
synchronizing automaton with $n$ states and $\tau$ is an atom of $\Cong(\A)$.  Moreover,
$N$ is an ideal of $M(\A)$ with $\Syn(\A)\subseteq N\subseteq I(\tau)$.  We put $S:=M(\A)/N$, we denote
by $\pi_N:M(\A)\to S$ the Rees morphism, and we set
\[
U:=U_\tau,
\qquad
J_\tau:=\pi_N\bigl(\Syn(\A/\tau)\bigr)\unlhd S.
\]
We call $J_\tau$ the \emph{fibre ideal}.  We identify a nonzero element of $S$ with its unique representative in
$M(\A)\setminus N$.  Thus the nonzero elements of $S$ are transformations of $Q$.  Since
$N\subseteq I(\tau)$, by Lemma~\ref{lem:vertical-module} the action of $M(\A)$ on $U$
factors through $S$.  In Subsection~\ref{ssec:residual-construction} we show that every
minimum-state counterexample fits into this setting.

A nonzero $0$-minimal ideal $\mathcal K\subseteq S$ with $\mathcal K^2\ne0$ is called a
\emph{core}.  The condition $\mathcal K^2\ne0$ is not automatic: a finite $0$-minimal
ideal may have zero square.  Under this condition $\mathcal K\simeq\M^0(G;R,L;P)$ by the
Rees--Suschkewitsch theorem \cite[Theorem~3.2.3]{Howie95}.  For a nonzero idempotent
$e\in\mathcal K$, the maximal subgroup $G_e:=e\mathcal K e\setminus\{0\}$ is isomorphic
to $G$, and we call it the \emph{local group} at $e$.  Thus all local groups of $\K$ are
isomorphic, and we say that $\K$ has \emph{trivial local groups} if one, hence every, local
group is trivial.  The following two facts are elementary, and we include their proofs.

\begin{lemma}\label{lem:local-permutation-action}
Let $\mathcal K$ be a completely $0$-simple ideal of $S$, let $e\in\mathcal K$ be a nonzero idempotent, and put $F:=Qe$.  Then every $g\in G_e$ restricts to a permutation of $F$, and these restrictions define an action of $G_e$ on $F$ in which $e$ acts as the identity.
\end{lemma}
\begin{proof}
Let $g\in G_e$, and let $g'$ be its inverse in $G_e$.  Then $g=eg=ge$ and $gg'=e$.  Hence $Fg=Qeg=Qg=Qge\subseteq Qe=F$, and $|F|=|Qgg'|\le|Qg|=|Fg|$.  Thus $Fg=F$, and $g$ restricts to a permutation of $F$.  The idempotent $e$ fixes $F$ pointwise, and $x(gh)=(xg)h$ for $x\in F$, so restriction is a group homomorphism $G_e\to\Sym(F)$.
\end{proof}

\begin{lemma}\label{lem:green-in-core}
Let $\K$ be a completely $0$-simple ideal of $S$ and let $x,y\in\K\setminus\{0\}$.
\begin{enumerate}[label=\textup{(\roman*)}]
\item $x\mathrel{\mathcal R}y$ in $S$ if and only if $x\mathrel{\mathcal R}y$ in $\K$, and similarly for $\mathcal L$.
\item If $x\mathrel{\mathcal L}y$, then $Qx=Qy$.
\item Every $\mathcal L$-class of $\K\setminus\{0\}$ contains an idempotent.
\end{enumerate}
\end{lemma}
\begin{proof}
(i) Let $x=ys$ with $s\in S^1$.  Since $\K$ is regular, there is $y'\in\K$ with $yy'y=y$, and then $x=y(y'ys)$ with $y'ys\in\K$.  The argument for $\mathcal L$ is dual, and the converse implications are clear.
(ii) If $x=sy$ and $y=tx$ with $s,t\in S^1$, these are equalities of transformations, because the products are nonzero.  Hence $Qx\subseteq Qy\subseteq Qx$.
(iii) Write $\K\simeq\M^0(G;R,L;P)$.  The matrix $P$ has no zero row, and if $P_{\lambda i}\ne0$, then the $\mathcal L$-class $\lambda$ contains the idempotent $(i,P_{\lambda i}^{-1},\lambda)$.
\end{proof}

\subsection{The residual core of a minimum-state counterexample}\label{ssec:residual-construction}

\begin{lemma}
\label{lem:minimum-counterexample-residual}
Let $\A$ be a counterexample to the \v{C}ern\'y conjecture with the minimum number of states.  Then $\A$ is strongly connected and is simple, quasi-simple, or radical.
\end{lemma}
\begin{proof}
By \cite[Proposition~2.1]{RV25}, $\A$ is strongly connected.  Every proper quotient of $\A$ has fewer states, so it satisfies the \v{C}ern\'y conjecture.  By Proposition~\ref{prop:background}(iv), no nontrivial congruence of $\A$ has a class of size one or two.  Hence, for every $\theta\in\Cong(\A)$ with $\theta\ne\Delta_Q$, the quotient $\A/\theta$ has at most $n/3$ states, and it has a reset word of length at most $(n/3-1)^2$.
Assume first that $\A$ is semisimple.  If $\A$ is neither simple nor quasi-simple, then Proposition~\ref{prop:background}(iii) gives $\rt(\A)\le(n-1)^2$, a contradiction.

Assume now that $\A$ is not semisimple.  Then $\A$ is not simple, by Proposition~\ref{prop:background}(i).  Suppose that $\Cong(\A)$ has two distinct atoms $\alpha,\beta$.  Then $\alpha\cap\beta=\Delta_Q$.  Let $u_\alpha,u_\beta$ be shortest reset words of $\A/\alpha$ and $\A/\beta$.  The set $Qu_\alpha u_\beta$ lies in one $\alpha$-class and in one $\beta$-class, so it is a single state.  Thus $\rt(\A)\le2(n/3-1)^2<(n-1)^2$, a contradiction.  Hence $\A$ has a monolith $\sigma$.  Suppose that $\Rad(\A/\sigma)=\Rad(\A)$.  By \cite[Lemma~6.1]{RV25} the congruence $\rho(\Rad(\A))$ is nontrivial, so it contains $\sigma$, and $\Rad(\A)\subseteq I(\sigma)$ by the Galois connection.  Let $u$ be a shortest reset word of $\A/\sigma$.  Then $u\in\Rad(\A/\sigma)=\Rad(\A)\subseteq I(\sigma)$, and $u^2$ is reset by Lemma~\ref{lem:quotient-fibre-product}.  Thus $\rt(\A)\le2(n/3-1)^2<(n-1)^2$, a contradiction.  Therefore $\Rad(\A/\sigma)\ne\Rad(\A)$, and $\A$ is radical.
\end{proof}

Let $\A$ be a strongly connected synchronizing automaton which is simple, quasi-simple or radical.  We associate with $\A$ the following data:
\begin{equation}\label{eq:residual-data}
\tau:=
\begin{cases}
\nabla_Q,&\A\text{ simple},\\
\sigma,&\A\text{ quasi-simple or radical},
\end{cases}
\qquad
N:=\Rad(\A),
\qquad
S:=M(\A)/N,
\end{equation}
where $\sigma$ denotes the monolith in the last two cases.  For simple and
quasi-simple automata $N=\Syn(\A)$ by
Proposition~\ref{prop:background}(i).  The congruence $\tau$ is an atom of $\Cong(\A)$: if
$\A$ is simple, then $\Cong(\A)=\{\Delta_Q,\nabla_Q\}$, and the monolith is an atom by
definition.  The next lemma shows that these data satisfy the standing assumptions of this section.

\begin{lemma}
\label{lem:residual-annihilator}
Let $\tau$, $N$ and $S$ be as in \eqref{eq:residual-data}.  Then $\Syn(\A)\subseteq N\subseteq I(\tau)$.  In particular $U_\tau N=0$, and the action of $M(\A)$ on $U_\tau$ factors through $S$.
\end{lemma}
\begin{proof}
In the simple case $\tau=\nabla_Q$ and
$I(\tau)=\Syn(\A)=N$.  In the quasi-simple case the equality
$I(\sigma)=\Syn(\A)=N$ is part of the definition.  In the radical case
put $\rho=\rho(\Rad(\A))$.  Since $\A$ is not semisimple, $\rho\ne\Delta_Q$ by \cite[Lemma~6.1]{RV25}, and the monolith property implies that
$\sigma\subseteq\rho$.  The Galois connection yields $N=\Rad(\A)\subseteq I(\rho)\subseteq I(\sigma)=I(\tau)$. The last assertion follows from Lemma~\ref{lem:vertical-module}.
\end{proof}

The following table describes the data and the location of the residual core in each
of the three classes of Lemma~\ref{lem:minimum-counterexample-residual}.

\[
\begin{array}{c|c|c|c}
\text{class of }\A & \tau & N & \text{location of the core}\\ \hline
\text{simple} & \nabla_Q & \Syn(\A) & S\\
\text{quasi-simple} & \sigma & \Syn(\A) & J_\sigma\\
\text{radical} & \sigma & \Rad(\A) & J_\sigma.
\end{array}
\]
For a quasi-simple automaton, $\K\subseteq J_\sigma$ as soon as $J_\sigma\ne0$, in particular
for a minimum-state counterexample (Proposition~\ref{prop:residual-core}).

We show that, for a radical automaton, the fibre ideal $J_\sigma$ is nonzero and contains a
unique nonzero $0$-minimal ideal of $S$.

\begin{lemma}\label{lem:radical-core}
Let $\A$ be a radical automaton with monolith $\sigma$, and put $N=\Rad(\A)$ and $S=M(\A)/N$.  Then $S$ has no nonzero nilpotent ideal, $J_\sigma=\pi_N(\Syn(\A/\sigma))\ne0$, and $J_\sigma$ contains a unique nonzero $0$-minimal ideal of $S$.  This ideal is completely $0$-simple.
\end{lemma}
\begin{proof}
If $L$ is a nilpotent ideal of $S$, then its inverse image in $M(\A)$ has a power contained in $N=\Rad(\A)$, and a further power contained in $\Syn(\A)$.  Hence this inverse image is contained in $\Rad(\A)$, and $L=0$.
We always have $\Rad(\A)\subseteq\Rad(\A/\sigma)$: a power of $\Rad(\A)$ lies in
$\Syn(\A)\subseteq\Syn(\A/\sigma)$, so the image of $\Rad(\A)$ is a nilpotent ideal of
$(\A/\sigma)^\star$.  Assume by contradiction that $J_\sigma=0$, that is
$\Syn(\A/\sigma)\subseteq\Rad(\A)$.  Then some power of $\Rad(\A/\sigma)$ lies in
$\Syn(\A/\sigma)\subseteq\Rad(\A)$, and a further power lies in $\Syn(\A)$, so
$\Rad(\A/\sigma)\subseteq\Rad(\A)$.  Hence $\Rad(\A)=\Rad(\A/\sigma)$, and $\A$ is not
radical, a contradiction.  Thus $J_\sigma\ne0$, and by finiteness it contains a nonzero
$0$-minimal ideal of $S$.

Suppose that two distinct such ideals $K_1,K_2$ exist.  By
Proposition~\ref{prop:background}(v), one of their inverse images, say
$\widetilde K_1$, has nontrivial common kernel.  The monolith is contained in this
kernel, so $\widetilde K_1\subseteq I(\sigma)$.  Every representative of a nonzero element of $K_1$ also resets $\A/\sigma$.  Hence, for
any two such representatives $x,y$, the product $xy$ is reset by
Lemma~\ref{lem:quotient-fibre-product}.  Thus $K_1^2=0$ in $S$, against the first assertion.  Finally, the unique ideal has nonzero square by the first assertion, so it is completely $0$-simple by the fact recalled in Subsection~\ref{ssec:dictionary}.
\end{proof}

\begin{example}[A zero monolith fibre]\label{ex:radical-zero-fibre}
The following automaton is radical in the sense of \cite[Definition~7.1]{RV25} but
not in ours, and its fibre ideal $J_\sigma$ is zero.  On $Q=\{0,1,2,3\}$ take $a=(0,0,0,1)$ and
$b=(0,2,1,0)$, where a tuple lists the images of $0,1,2,3$.
Put $c=ab=(0,0,0,2)$,
$e=b^2=(0,1,2,0)$, and let $z=(0,0,0,0)$ be the constant map.  Then $M(\A)=\{1,a,b,c,e,z\}$, $\Syn(\A)=\{z\}$, $\Rad(\A)=\{a,c,z\}$. Indeed, $\{a,c,z\}$ is an ideal whose square is $\{z\}$, whereas $1$ and $e$ are
non-reset idempotents and $b^2=e$, so no other element belongs to the radical.
The congruence lattice is the chain
\[
\Delta_Q<\sigma<\rho<\nabla_Q,\qquad
\sigma=\{\{0\},\{1,2\},\{3\}\},\quad
\rho=\{\{0,1,2\},\{3\}\}.
\]
To check this, the pair $1\sim2$ generates $\sigma$. Either $0\sim1$ or $0\sim2$
generates $\rho$. Any identification involving $3$ generates the universal relation.
Also $\rho=\rho(\Rad(\A))$.  Both letters reset the two-state quotient $\A/\rho$,
so the inverse image of $\Rad(\A/\rho)$ is $M(\A)\setminus\{1\}$, strictly larger
than $\Rad(\A)$.  Thus $\A$ is radical in the sense of Definition~7.1 of
\cite{RV25}.  Nevertheless no nonconstant element of $M(\A)$ has image in a single
$\sigma$-class, and hence $\Syn(\A/\sigma)=\Syn(\A)$, $J_\sigma=0$.  Thus the non-vanishing part of \cite[Proposition~7.6]{RV25} fails for this automaton.
With our definition the automaton is not radical, because $\Rad(\A/\sigma)=\Rad(\A)$, and
Lemma~\ref{lem:radical-core} does not apply.
\end{example}

\begin{proposition}\label{prop:residual-core}
Let $\A$ be a minimum-state counterexample, with the data \eqref{eq:residual-data}.  Then $J_\tau$ contains a nonzero completely $0$-simple ideal $\K$ of $S$, called the \emph{residual core}.  More precisely:
\begin{enumerate}[label=(\roman*)]
\item in the simple case, $J_\tau=S$ and $\K$ is the unique nonzero $0$-minimal ideal of $S$;
\item in the quasi-simple case, $\K$ is the unique nonzero $0$-minimal ideal of $S$, and $\K\subseteq J_\sigma$;
\item in the radical case, $\K$ is the unique nonzero $0$-minimal ideal of $S$ contained in $J_\sigma$.
\end{enumerate}
\end{proposition}
\begin{proof}
In the first two cases $S=\A^\star$ has a unique nonzero $0$-minimal ideal $\K$ by Proposition~\ref{prop:background}(i)--(ii), and $\Rad(\A^\star)=0$.  Hence $\K^2\ne0$, and $\K$ is completely $0$-simple.  In the quasi-simple case $J_\sigma\ne0$.  Otherwise $\Syn(\A/\sigma)=\Syn(\A)$, and a reset word of the quotient would reset $\A$, against minimality.  So the nonzero ideal $J_\sigma$ contains $\K$.  The radical case is Lemma~\ref{lem:radical-core}.
\end{proof}

The nonzero idempotents of the residual core are called \emph{core idempotents}, and the local groups $G_e$ at core idempotents $e$ are called \emph{residual local groups}.

\subsection{Cyclicity and primitive local groups}

We now study the local groups of a core contained in $J_\tau$.

\begin{lemma}\label{lem:root-cyclicity}
Let $\K\subseteq J_\tau$ be a nonzero completely $0$-simple ideal of $S$, put $B:=\langle\K\rangle_{\mathbb C}\subseteq\End_{\mathbb C}(U)$, let $e\in\mathcal K$ be a nonzero idempotent and put $F:=Qe$. Then $F$ is contained in one $\tau$-class, $|F|\ge2$, and for every distinct $p,q\in F$ we have $U=(\delta_p-\delta_q)B$.  Moreover, for the local group $G_e=e\mathcal K e\setminus\{0\}$, \begin{equation}\label{eq:local-root-cyclicity} \Aug_{\C}(F)=(\delta_p-\delta_q)\C G_e.
\end{equation}
\end{lemma}
\begin{proof}
Since $\mathcal K\subseteq J_\tau$, the transformation represented by $e$
belongs to $\Syn(\A/\tau)$, and hence $F$ lies in a single $\tau$-class.
If $|F|=1$, then $e$ is reset and therefore belongs to $\Syn(\A)\subseteq
N$, contrary to $e\ne0$ in $S$.
Fix $p\ne q$ in $F$, set $v:=\delta_p-\delta_q$, and put $U_v:=vB$. Since
$e$ fixes its image pointwise, $ve=v$, and therefore $U_v\ne0$. Since
$\mathcal K$ is a two-sided ideal of $S$, $BS\subseteq B$, so $U_v$ is
$S$-invariant. Define $x\equiv_vy\Leftrightarrow \delta_x-\delta_y\in U_v$. Since $U_v$ is a linear subspace, $\equiv_v$ is an equivalence relation.  Since $U_v$ is
$S$-invariant, $\equiv_v$ is compatible with every letter, so it is a congruence of
$\A$.
As $U_v\subseteq U$ by definition, by Lemma~\ref{lem:vertical-module} $\equiv_v\subseteq\tau$, and it is nontrivial because $p\equiv_vq$. Since $\tau$ is an atom of
$\Cong(\A)$, $\equiv_v=\tau$, and consequently $U_v$ contains every difference
between $\tau$-equivalent states.  This proves the first assertion.

Multiplying by $e$ we obtain $Ue=(\delta_p-\delta_q)Be$. The idempotent $e$ fixes $F$ pointwise.  Every generator
$\delta_x-\delta_y$ of $U$ is sent by $e$ to a difference of two points of
$F$, so $Ue\subseteq\Aug_{\C}(F)$.  Conversely, $F$ lies in one
$\tau$-class and $e$ fixes its points, so every difference of two points
of $F$ belongs to $Ue$.  Thus $Ue=\Aug_{\C}(F)$.
Since $v=ve$ and $B$ is spanned by $\K$, we have that $Ue=vBe=v\,eBe$ and
$eBe=\langle e\K e\rangle_{\C}=\operatorname{span}_{\C}(G_e)$.  Thus
$\Aug_{\C}(F)=v\,\C G_e$, which is \eqref{eq:local-root-cyclicity}.
\end{proof}

\begin{proposition}\label{prop:primitive-local-action}
Let $\K\subseteq J_\tau$ be a nonzero completely $0$-simple ideal of $S$.  For every nonzero idempotent $e\in\mathcal K$, the natural action $G_e\curvearrowright Qe$ is faithful.  Moreover, either $G_e=1$ and $|Qe|=2$, or $G_e$ acts primitively on $Qe$.
\end{proposition}
\begin{proof}
Put $F:=Qe$. If $g\in G_e$ fixes $F$ pointwise, then, since $g=eg$,
for every $x\in Q$ we have that $xg=(xe)g=xe$. Thus $g=e$, and the action is
faithful.
If $G_e=1$, \eqref{eq:local-root-cyclicity} implies that
$\Aug_{\C}(F)=\C(\delta_p-\delta_q)$, whence $|F|=2$.
Assume $G_e\ne1$. If the action is not transitive, faithfulness yields a
proper orbit $O\subsetneq F$ with at least two points. For $p\ne q$ in $O$, $(\delta_p-\delta_q)\C G_e\subseteq\Aug_{\C}(O) \subsetneq\Aug_{\C}(F)$, contrary to Lemma~\ref{lem:root-cyclicity}. If the action is transitive but imprimitive, let $\mathcal B$ be a
nontrivial block system and choose distinct $p,q$ in one block.  Every group
element sends that block onto another block, so
\[
(\delta_p-\delta_q)\C G_e
\subseteq
W_{\mathcal B}:=\bigoplus_{C\in\mathcal B}\Aug_{\C}(C).
\]
The inclusion $W_{\mathcal B}\subsetneq\Aug_{\C}(F)$ is proper because
$\dim W_{\mathcal B}=|F|-|\mathcal B|<|F|-1$.  This again contradicts \eqref{eq:local-root-cyclicity}.  Hence the action is
primitive.
\end{proof}
To distinguish cases according to the centre of the local group, we use the following
fact.

\begin{lemma}\label{lem:center-structure-group}
Let a finite group $G\ne1$ act faithfully and primitively on a finite set $F$.  Then either $Z(G)=1$, or $G\simeq C_p$ for a prime $p$ and $G$ acts regularly on $F$, so that $|F|=p$.
\end{lemma}
\begin{proof}
Assume that $Z:=Z(G)\ne1$.  The orbits of the normal subgroup $Z$ form a $G$-invariant
partition of $F$, and they are not all singletons because the action is faithful, so
$Z$ is transitive.  In a transitive abelian group all point stabilizers coincide, so
they fix every point and are trivial, that is, $Z$ is regular.  Fix $x_0\in F$, and for
$g\in G$ let $z_g\in Z$ be the element with $x_0g=x_0z_g$.  For every $z\in Z$ we have
that $(x_0z)g=(x_0g)z=x_0z_gz=(x_0z)z_g$, so $g=z_g$, and thus $G=Z$ is abelian and
regular.  Finally, for a regular group the blocks containing $x_0$ are the sets $x_0K$
with $K\le G$, so primitivity forces $G$ to have no proper nontrivial subgroup, that is
$G\simeq C_p$.
\end{proof}

\subsection{Cores with trivial local groups}

\begin{lemma}\label{lem:core-constant-rank}
Let $\K$ be a completely $0$-simple ideal of $S$.  Then all the nonzero elements of $\K$ have the same rank as transformations of $Q$.
\end{lemma}
\begin{proof}
For nonzero $x,y\in\K$, complete $0$-simplicity implies that $x=ayb$ and $y=cxd$
with factors in $S^1$.  Since the products are nonzero, these are equalities of the
representing transformations.  Composition cannot increase transformation rank, hence
$\rk(x)\le\rk(y)\le\rk(x)$.
\end{proof}

In the rest of this subsection $\K\subseteq J_\tau$ is a nonzero completely $0$-simple
ideal of $S$ with trivial local groups.  We show that every element of $\K$ is
annihilated by a word of length at most $n-1$.  Since the local groups are trivial, we write $\K=\M^0(\{1\};R,L;P)$, and we denote the nonzero elements of $\K$ by pairs $(i,\lambda)\in R\times L$.  Thus $(i,\lambda)(j,\mu)=(i,\mu)$ if $P_{\lambda j}\ne0$, and $(i,\lambda)(j,\mu)=0$ otherwise.  The elements with first coordinate $i$ form an $\mathcal R$-class, and those with second coordinate $\lambda$ form an $\mathcal L$-class.  By Lemma~\ref{lem:green-in-core}, these classes are the same in $S$.  Fix a nonzero idempotent $e=(i_0,\lambda_0)\in\K$ and two distinct points $p,q\in Qe$.  They exist because $e$ is not a reset map.  For $\lambda\in L$ put $k_\lambda:=(i_0,\lambda)$ and
\[
p_\lambda:=pk_\lambda,
\qquad
q_\lambda:=qk_\lambda,
\qquad
v_\lambda:=\delta_{p_\lambda}-\delta_{q_\lambda}.
\]
Since $ek_\lambda=k_\lambda$ and the two elements have the same rank by Lemma~\ref{lem:core-constant-rank}, the map $k_\lambda$ is injective on $Qe$.  Hence $p_\lambda\ne q_\lambda$ and $v_\lambda\ne0$.  Moreover $Qe$ lies in one $\tau$-class, because $e$ resets $\A/\tau$.  So the vector $v:=\delta_p-\delta_q$ belongs to $U$, and $v_\lambda=vk_\lambda$.

\begin{lemma}\label{lem:fixed-point-transport}
\begin{enumerate}[label=\textup{(\roman*)}]
\item Let $x=(i,\lambda)\in\K\setminus\{0\}$, and let $z\in S$ be such that $xz\ne0$.  Then $xz=(i,\mu)$ for some $\mu\in L$, and $p_\lambda z=p_\mu$, $v_\lambda z=v_\mu$.
\item For every $k=(i,\mu)\in\K$ we have that $v_\lambda k=v_\mu$ if $P_{\lambda i}\ne0$, and $v_\lambda k=0$ otherwise.
\end{enumerate}
\end{lemma}
\begin{proof}
(i) The nonzero element $xz$ is $\mathcal J$-equivalent to $x$, so $xz\mathrel{\mathcal R}x$ by stability, and $xz=(i,\mu)$ for some $\mu$.  Since $x\mathrel{\mathcal L}k_\lambda$, there are $c,d\in S^1$ with $x=ck_\lambda$ and
$k_\lambda=dx$.  Then $xz=c(k_\lambda z)$ and $k_\lambda z=d(xz)$, so $k_\lambda z\ne0$ and
$k_\lambda z\mathrel{\mathcal L}xz$.  The elements
$k_\lambda z$ and $k_\lambda$ are nonzero and lie in the same $\mathcal J$-class, so by
stability (Subsection~\ref{ssec:dictionary}) $k_\lambda z\mathrel{\mathcal R}k_\lambda$.  Hence $k_\lambda z$ has first coordinate $i_0$ and second coordinate $\mu$, that is, $k_\lambda z=k_\mu$.  Therefore $p_\lambda z=pk_\mu=p_\mu$, in the same way
$q_\lambda z=q_\mu$, and thus $v_\lambda z=v_\mu$.
(ii) The product $k_\lambda k=(i_0,\lambda)(i,\mu)$ is nonzero if and only if $P_{\lambda i}\ne0$.  In this case we apply (i) with $x=k_\lambda$
and $z=k$.  Otherwise $k_\lambda k\in N\subseteq I(\tau)$, so it acts as $0$ on $U$ by
Lemma~\ref{lem:vertical-module}, and $v_\lambda k=v(k_\lambda k)=0$.
\end{proof}

\begin{lemma}\label{lem:fixed-point-positivity}
If $\sum_{\lambda\in L}c_\lambda v_\lambda=0$ with $c_\lambda\ge0$ for every $\lambda$, then $c_\lambda=0$ for every $\lambda$.
\end{lemma}
\begin{proof}
Fix $i\in R$ and $\mu\in L$, and apply the element $(i,\mu)\in\K$ to the relation.  By
Lemma~\ref{lem:fixed-point-transport}(ii) we get
$\bigl(\sum_{\lambda:P_{\lambda i}\ne0}c_\lambda\bigr)v_\mu=0$.  Since $v_\mu\ne0$ and
the coefficients are nonnegative, $c_\lambda=0$ whenever $P_{\lambda i}\ne0$.  The sandwich matrix has no zero row, so for every $\lambda$ there is some $i$ with
$P_{\lambda i}\ne0$.  Hence $c_\lambda=0$ for every $\lambda$.
\end{proof}

\begin{lemma}\label{lem:fixed-point-unreachable}
The set $\mathcal P:=\{p_\lambda:\lambda\in L\}$ is a proper subset of $Q$.
\end{lemma}
\begin{proof}
Assume by contradiction that $\mathcal P=Q$.  For every $x\in Q$ choose $\lambda(x)\in L$
with $p_{\lambda(x)}=x$, and consider the map $f:Q\to Q$ defined by
$f(x):=q_{\lambda(x)}$.  Since $Q$ is finite, $f$ has a cycle, that is, there are
distinct states $x_1,\ldots,x_m$ such that $f(x_j)=x_{j+1}$ for $1\le j<m$ and
$f(x_m)=x_1$.  The indices $\lambda(x_1),\ldots,\lambda(x_m)$ are distinct, because the
points $p_{\lambda(x_j)}=x_j$ are distinct, and
\[
\sum_{j=1}^m v_{\lambda(x_j)}=\sum_{j=1}^m\bigl(\delta_{x_j}-\delta_{f(x_j)}\bigr)=0.
\]
This is a nonnegative relation with coefficients not all zero, against
Lemma~\ref{lem:fixed-point-positivity}.
\end{proof}

\begin{lemma}\label{lem:core-short-zero}
For every $x\in\K\setminus\{0\}$ there is $z\in\Sigma^*$ with $|z|\le n-1$ and $xz=0$ in $S$.
\end{lemma}
\begin{proof}
Write $x=(i,\lambda)$, and choose $y\in Q\setminus\mathcal P$ by
Lemma~\ref{lem:fixed-point-unreachable}.  By strong connectivity there is a word $z$ with
$p_\lambda z=y$, and a shortest one has length at most $n-1$.  If $xz\ne0$, then by
Lemma~\ref{lem:fixed-point-transport}(i), $y=p_\lambda z=p_\mu\in\mathcal P$,
where $xz=(i,\mu)$.  This is a contradiction, so $xz=0$ in $S$.
\end{proof}

\subsection{Lifting reset words}

\begin{lemma}\label{lem:core-idempotent-span}
Let $\K\subseteq J_\tau$ be a nonzero completely $0$-simple ideal of $S$.  Then there are nonzero idempotents $e_1,\ldots,e_t\in\K$ such that $U=Ue_1+\cdots+Ue_t$ and $t\le\dim U=n-|Q/\tau|$.
\end{lemma}
\begin{proof}
Put $B:=\langle\K\rangle_{\mathbb C}$ and let $f\in\K$ be a nonzero idempotent.  Its image
lies in one $\tau$-class and $f$ fixes it pointwise, so $Uf=\Aug_{\mathbb C}(Qf)$.  For
$x\in\K\setminus\{0\}$, regularity provides $y\in\K$ with $xyx=x$, and with $f:=yx$ we
have that $f^2=f\ne0$ and $Ux=Uxf\subseteq Uf$.  Since $\K$ spans $B$, we get
$UB=\sum_f\Aug_{\mathbb C}(Qf)$, the sum over the nonzero idempotents of $\K$.  This space is spanned by differences $\delta_p-\delta_q$.  It is invariant under
$M(\A)$, because $BS\subseteq B$.  As in the proof of Lemma~\ref{lem:root-cyclicity}, the relation
$p\equiv q\Leftrightarrow\delta_p-\delta_q\in UB$ is then a congruence of $\A$.  It is nontrivial because $Uf\ne0$.  It is contained in $\tau$ by
Lemma~\ref{lem:vertical-module}, since $UB\subseteq U$.  Since $\tau$ is an atom, the two
congruences coincide, and thus $UB=U$.  Finally, we choose idempotents one at a time until
their images span $U$.  Each new one increases the dimension, so at most $\dim U$ are
needed.  By Subsection~\ref{ssec:vertical}, $\dim U=n-|Q/\tau|$.
\end{proof}

\begin{proposition}\label{prop:vertical-suffix}
Let $\A$ be a strongly connected synchronizing automaton with $n$ states, and let $\tau$ be an atom of $\Cong(\A)$.  Let $N$ be an ideal of $M(\A)$ with $\Syn(\A)\subseteq N\subseteq I(\tau)$.  Let $\K\subseteq J_\tau$ be a nonzero completely $0$-simple ideal of $S=M(\A)/N$ with trivial local groups.  Put $s:=|Q/\tau|$.  Then there is $w\in I(\tau)$ with $|w|\le(n-s)(n-1)$.  In particular
\[
\rt(\A)\le\rt(\A/\tau)+(n-s)(n-1),
\]
and if $\A/\tau$ satisfies the \v{C}ern\'y conjecture, then
\[
\rt(\A)\le(n-1)^2-(n-s)(s-1)\le(n-1)^2.
\]
\end{proposition}
\begin{proof}
Take $e_1,\ldots,e_t$ as in Lemma~\ref{lem:core-idempotent-span}.  Put $w_0=\varepsilon$ and $w_j=w_{j-1}z_j$.  Here $z_j=\varepsilon$ if $e_jw_{j-1}=0$ in
$S$.  Otherwise $z_j$ is given by Lemma~\ref{lem:core-short-zero} applied to
$e_jw_{j-1}$, so that $|z_j|\le n-1$ and $e_jw_{j-1}z_j=0$.  Annihilated idempotents stay annihilated, so
$w:=w_t$ satisfies $e_jw=0$ for every $j$, and $Uw=\sum_jUe_jw=0$.  By
Lemma~\ref{lem:vertical-module}, $w\in I(\tau)$, and
$|w|\le t(n-1)\le(n-s)(n-1)$.  If $u$ is a shortest reset word of $\A/\tau$, then
$uw\in\Syn(\A)$ by Lemma~\ref{lem:quotient-fibre-product}, and
$(s-1)^2+(n-s)(n-1)=(n-1)^2-(n-s)(s-1)$.
\end{proof}

Proposition~\ref{prop:vertical-suffix} requires a core with trivial local groups.  This hypothesis can fail for the residual core of a radical automaton, whose local group may be $C_2$ (next example), and of a quasi-simple automaton (Example~\ref{ex:balanced-cuts}).

\begin{example}[A radical core with local group $C_2$]\label{ex:radical-nontrivial-core}

On $Q=\{0,1,2,3\}$ take the transformations $a=(0,0,0,3)$, $b=(3,1,2,0)$ and
$c=(1,2,3,1)$, where a tuple lists the images of $0,1,2,3$.
The automaton is strongly connected, because $c$ is a cycle on $\{1,2,3\}$ and $b$
interchanges $0$ and $3$.  The word $ac$ is reset.  The partition
$\sigma=\{\{0,3\},\{1\},\{2\}\}$ is a congruence.
Let $\theta$ be a congruence with $\theta\not\subseteq\sigma$, and let $x\ne y$ be $\theta$-equivalent with $\{x,y\}\ne\{0,3\}$.  The letter $c$ maps $\{x,y\}$ to two distinct points of $\{1,2,3\}$.  Since $c$ is a $3$-cycle on $\{1,2,3\}$, these three points lie in one $\theta$-class, and applying $b$ to $1\mathrel\theta3$ gives $1\mathrel\theta0$.  Hence $\theta=\nabla_Q$, and $\Cong(\A)=\{\Delta_Q,\sigma,\nabla_Q\}$.

The quotient has a reset letter $a$, a three-cycle $c$, and the identity letter $b$.
The ideal $L=\Syn(\A/\sigma)\cap I(\sigma)$ has square contained in $\Syn(\A)$,
so $L\subseteq\Rad(\A)$.  It contains the non-reset map $ca=(0,0,3,0)$.
Hence $\A$ is not semisimple.  The congruence $\rho(\Rad(\A))$ is nontrivial by \cite[Lemma~6.1]{RV25}, and it is
not universal because $ca\in\Rad(\A)$ is not reset.  Thus $\rho(\Rad(\A))=\sigma$.  The
non-reset idempotent $a$ belongs to $\Syn(\A/\sigma)$ but not to $\Rad(\A)$.  Hence
$\Rad(\A/\sigma)\ne\Rad(\A)$, and $\A$ is radical.

The fibre ideal in $M(\A)/\Rad(\A)$ is nonzero because it contains $a$.
By Lemma~\ref{lem:radical-core} it contains a unique core $\K$.
Every nonzero element of the fibre has image $\{0,3\}$, since the other classes are
singletons.  Let $e$ be a nonzero core idempotent.  The element $ebe=eb$ interchanges the
two points of $Qe$ and has square $e$, so it is nonzero.  Thus $G_e=C_2$, and the residual core of a radical automaton need not have trivial local
groups.
\end{example}

The hypothesis of trivial local groups can be weakened as follows.

\begin{definition}\label{def:fixed-point}
Let $\K$ be a completely $0$-simple ideal of a Rees quotient of $M(\A)$.  We say that $\K$ satisfies the \emph{fixed point condition} if, for some nonzero idempotent $e\in\K$, the local group $G_e$ fixes a point of $Qe$.
\end{definition}

\begin{remark}\label{rem:fixed-point-trivial}
If $\K$ has trivial local groups, then it satisfies the fixed point condition.  If $\K\subseteq J_\tau$ as in the setting of this section, the converse also holds: a nontrivial local group acts primitively on $Qe$ by Proposition~\ref{prop:primitive-local-action}, so it has no fixed point.
\end{remark}

\begin{theorem}
\label{thm:trivial-unique-core}
Let $\A=(Q,\Sigma,\delta)$ be a strongly connected synchronizing automaton with $n=|Q|$ states.  Assume that $\A^\star=M(\A)/\Syn(\A)$ has a unique nonzero $0$-minimal ideal $\K$, that $\K^2\ne0$, and that $\K$ satisfies the fixed point condition.  Then $\rt(\A)\le(n-1)^2$.  In particular, this holds if $\K$ has trivial local groups.
\end{theorem}

\begin{proof}
For $\theta\in\Cong(\A)$, the quotient map $M(\A)\to M(\A/\theta)$ sends $\Syn(\A)$ into
$\Syn(\A/\theta)$.  Hence it induces a surjective morphism
$\pi_\theta:\A^\star\to(\A/\theta)^\star$.  Since
$\pi_{\Delta_Q}=\id$ and $\K\ne0$, the set of congruences $\theta$ with
$\pi_\theta(\K)\ne0$ is nonempty. Choose $\theta$ maximal in this set, and put $\B:=\A/\theta$, $\bar Q:=Q/\theta$, $m:=|\bar Q|$
and $\K':=\pi_\theta(\K)$.  The automaton $\B$ is strongly connected and synchronizing, and $m\ge2$ because $\B^\star\supseteq\K'\ne\{0\}$.

\medskip\noindent\emph{Step 1: $\Syn(\B)=\Syn(\A)$.}
The set $Z_\theta:=\pi_\theta^{-1}(0)$ is an ideal of $\A^\star$.  If $Z_\theta\ne0$,
then by uniqueness of $\K$ every nonzero ideal of $\A^\star$ contains $\K$, so
$\K\subseteq Z_\theta$ and $\pi_\theta(\K)=0$, a contradiction.  Thus $Z_\theta=0$,
that is, a word resetting $\B$ already resets $\A$:
\begin{equation}\label{eq:trivcore-same-reset}
\Syn(\B)=\Syn(\A)\quad\text{as languages over }\Sigma.
\end{equation}

\medskip\noindent\emph{Step 2: $\K'$ inherits the hypotheses.}
The inverse image under $\pi_\theta$ of a nonzero ideal of $\B^\star$ is a nonzero ideal
of $\A^\star$, so it contains $\K$.  Therefore every nonzero ideal of $\B^\star$ contains
$\K'$, and $\K'$ is the unique nonzero $0$-minimal ideal of $\B^\star$.  Since $\K^2=\K$ and $Z_\theta=0$, we have $\K'^2=\pi_\theta(\K^2)=\K'\ne0$, so $\K'$ is completely $0$-simple by the fact recalled in Subsection~\ref{ssec:dictionary}.  Let $e\in\K$ be a nonzero idempotent and $p\in Qe$ a point fixed by $G_e$.  Since $\pi_\theta$ vanishes only at $0$ on $\K$, the local group of $\K'$ at $\pi_\theta(e)$ is the image of $G_e$.  It fixes the class of $p$ in $\bar Q\cdot\pi_\theta(e)$, so $\K'$ satisfies the fixed point condition.

\medskip\noindent\emph{Step 3: $\B$ is simple or quasi-simple.}
Suppose first that $\B$ is simple.  Then $\nabla_{\bar Q}$ is an atom of $\Cong(\B)$, so by
Remark~\ref{rem:fixed-point-trivial} the core $\K'$ has trivial
local groups.  We apply Proposition~\ref{prop:vertical-suffix} to $\B$ with
$\tau=\nabla_{\bar Q}$, $N=\Syn(\B)$ and the core $\K'$.  Since $\B/\nabla_{\bar Q}$ has one state, we
have $s=1$, and we obtain $w\in I_\B(\nabla_{\bar Q})=\Syn(\B)$ with $|w|\le(m-1)^2$.

Assume now that $\B$ is not simple.  Congruences of $\B$ correspond to congruences of $\A$ containing $\theta$.  By the
maximality of $\theta$, the image of $\K'$ in $(\B/\rho)^\star$ vanishes for every
nontrivial $\rho\in\Cong(\B)$, that is,
\begin{equation}\label{eq:trivcore-in-fibres}
\K'\subseteq J_\rho:=\Syn(\B/\rho)/\Syn(\B)
\qquad\text{for every }\rho\ne\Delta_{\bar Q}.
\end{equation}
Choose a nonzero idempotent $f\in\K'$ and distinct $x,y\in \bar Q\cdot f$.  Such points
exist, because a rank-one element of $M(\B)$ lies in $\Syn(\B)$ and is $0$ in $\B^\star$.
By \eqref{eq:trivcore-in-fibres}, $\bar Q\cdot f$ is contained in a single $\rho$-class for
every nontrivial $\rho$, so $x\,\rho\,y$.  Thus
$\sigma:=\bigcap_{\rho\in\Cong(\B),\ \rho\ne\Delta_{\bar Q}}\rho$ contains $(x,y)$.  Hence
$\sigma$ is nontrivial, and it is the monolith of $\B$.
We claim that $I_\B(\sigma)=\Syn(\B)$.  Otherwise $I':=I_\B(\sigma)/\Syn(\B)$ is a
nonzero ideal of $\B^\star$, and thus $\K'\subseteq I'$. On the other hand
\eqref{eq:trivcore-in-fibres} applied to $\sigma$ implies that $\K'\subseteq J_\sigma$.  By
Lemma~\ref{lem:quotient-fibre-product}, $\Syn(\B/\sigma)I_\B(\sigma)\subseteq\Syn(\B)$,
that is $J_\sigma I'=0$.  Therefore $(\K')^2=0$, against the fact that $\K'$ is completely
$0$-simple and nonzero.  Thus $\B$ is quasi-simple with monolith $\sigma$.  Since $\sigma$ is an atom and
$\K'\subseteq J_\sigma$, as before $\K'$ has trivial local groups.  Put $s:=|\bar Q/\sigma|$.  Proposition~\ref{prop:vertical-suffix}, applied to $\B$ with
$\tau=\sigma$, $N=\Syn(\B)$ and the core $\K'$, gives $w\in I_\B(\sigma)=\Syn(\B)$ with
$|w|\le(m-s)(m-1)\le(m-1)^2$.

\medskip\noindent\emph{Step 4: conclusion.}
In both cases $w\in\Syn(\B)$ and $|w|\le(m-1)^2$.  By
\eqref{eq:trivcore-same-reset}, $w\in\Syn(\A)$, and $m\le n$ implies that
$\rt(\A)\le|w|\le(n-1)^2$.
\end{proof}

A nontrivial local group is never aperiodic, so Theorem~\ref{thm:trivial-unique-core} is not covered by the aperiodic case whenever $G_e\ne1$.  If $\A$ is simple, then $\nabla_Q$ is an atom of $\Cong(\A)$ and $J_{\nabla_Q}=\A^\star$, so by Remark~\ref{rem:fixed-point-trivial} a local group with a fixed point is trivial.  The next example shows that for non-simple automata the fixed point condition is weaker than the triviality of the local groups.

\begin{example}\label{ex:fixed-point-C2}
Let $m\ge2$, and let $r\ge3$ be such that $r^3>6r(m+1)-6$, for instance $r=2m+1$.  Let $Q$ consist of the $n=r(m+1)$ states $f_i$ and $z_{i,k}$, with $i\in\mathbb Z/(m+1)\mathbb Z$ and $k\in\mathbb Z/(r-1)\mathbb Z$.  Put $Z_i:=\{z_{i,k}:k\in\mathbb Z/(r-1)\mathbb Z\}$ and $B_i:=\{f_i\}\cup Z_i$.  Consider the following four letters.
\begin{itemize}
\item $c$ maps $f_i$ to $f_{i+1}$ for every $i$, $z_{i,k}$ to $z_{i+1,k}$ for $i\ne m$, and $z_{m,k}$ to $z_{0,k+1}$.
\item $g$ maps $f_0$ to $f_1$ and $z_{0,k}$ to $z_{1,k}$, and fixes the other states.
\item $d$ and $d'$ map $f_i$ to $f_0$ and $z_{i,k}$ to $z_{0,k}$ for $i\ne m$; moreover $d$ maps $B_m$ to $f_0$ and $d'$ maps $B_m$ to $z_{0,1}$.
\end{itemize}
The automaton is strongly connected, because $c$ permutes the states $f_i$ cyclically and the states $z_{i,k}$ cyclically, $f_md'=z_{0,1}$ and $z_{m,1}d=f_0$.

Each letter is injective or constant on each block $B_i$.  If it is injective on $B_i$, it maps $B_i$ onto some $B_j$, $f_i$ to $f_j$, and $z_{i,k}$ to $z_{j,k+\delta}$ for some $\delta$ independent of $k$.  By induction on the length, every word has the same property.  If $w\in\{c,g\}^*$, then $Qw$ is a union of blocks.  Otherwise $w=uzv$ with $u\in\{c,g\}^*$ and $z\in\{d,d'\}$, so $Quz\subseteq B_0$ and $Qw\subseteq B_0v$, which is a block or a point.  Hence $\A$ is synchronizing, and every word has rank $1$ or a multiple of $r$.  Let $\K$ consist of $0$ and the elements of rank $r$.  By the property of the blocks, $\K$ is an ideal of $\A^\star$.  If $w$ is not reset and $w\notin\K$, then $Qw$ is a union of at least two blocks, so $Qwd=B_0$ and $wd\in\K$.  Hence every nonzero ideal of $\A^\star$ meets $\K\setminus\{0\}$.

We show that $\K\setminus\{0\}$ is a $\mathcal J$-class, so that $\K$ is the unique nonzero $0$-minimal ideal of $\A^\star$.  Let $x,y\in\K\setminus\{0\}$, with $Qy=B_j$ and $Qx=B_s$.  The element $x$ is injective on some block $B_l$: this is clear if $x\in\{c,g\}^*$, and otherwise $x=uzv$ as above, where $Qu$ contains a block $B_i$ with $i\ne m$ because $x$ is not reset, and $B_iz=B_0$.  Choose $h$ with $B_jc^h=B_l$.  Then $yc^hx$ has the same kernel as $y$ and image $B_s$.  The bijection $B_s\to B_j$ which carries $qyc^hx$ to $qy$ is the inverse of the bijection induced by $c^hx$ on $B_j$, so it maps $f_s$ to $f_j$ and $z_{s,k}$ to $z_{j,k+\delta}$ for some $\delta$.  Every such bijection is induced by $c^{t+a(m+1)}$ for some integer $a$, where $t\equiv j-s\pmod{m+1}$, because $c^{m+1}$ maps $z_{i,k}$ to $z_{i,k+1}$.  Hence $y\in M(\A)xM(\A)$.

The letter $d$ is an idempotent of rank $r$ with image $B_0$, so $\K^2\ne0$.  An element of $G_d$ maps $B_0$ onto $B_0$, fixes $f_0$ and maps $z_{0,k}$ to $z_{0,k+\delta}$ for some $\delta$, and $dc^{m+1}d$ gives $\delta=1$.  Thus $G_d\simeq C_{r-1}$ fixes $f_0$, and Theorem~\ref{thm:trivial-unique-core} applies.  As expected, $\A$ is not simple: the partition with classes $Z_i$ and $\{f_i\}$ is a congruence, and in the quotient the local group becomes trivial.  The letter $g$ has rank $rm$, so $\A^\star$ is not the union of its group of units and $\K$.

The condition on $r$ means that every letter has rank greater than $(6n-6)^{1/3}$; these automata are not covered by any of the cases listed in \cite{VolkovList}.
\end{example}

\subsection{Structure of the core and its maximal subgroups}

\begin{theorem}\label{thm:primitive-residual-cores}
Let $\A$ be a minimum-state counterexample to the \v{C}ern\'y conjecture. Then $\A$ belongs to one of the three residual classes: simple, quasi-simple, or radical. Let $\mathcal K$ be its residual core. Then $\mathcal K$ is completely $0$-simple. For every nonzero idempotent $e\in\mathcal K$, put $G_e:=e\mathcal K e\setminus\{0\}$. Then $G_e\ne1$ and $G_e$ acts faithfully and primitively on $Qe$.
\end{theorem}
\begin{proof}
Lemma~\ref{lem:minimum-counterexample-residual} gives the three residual classes, and
Proposition~\ref{prop:residual-core} gives the completely $0$-simple core.  By Lemma~\ref{lem:residual-annihilator}, we are in the setting
of this section.  If $G_e=1$, then $\K$ has trivial local groups.  The quotient
$\A/\tau$ has fewer states, and hence it satisfies the \v{C}ern\'y conjecture by
minimality.  Then Proposition~\ref{prop:vertical-suffix} shows that $\A$ also satisfies it, a
contradiction.  Thus $G_e\ne1$, and Proposition~\ref{prop:primitive-local-action} provides the
faithful primitive action.
\end{proof}

Trahtman \cite{Trahtman07} proved that every synchronizing automaton with aperiodic
transition monoid satisfies the \v{C}ern\'y conjecture, with the bound
$\rt(\A)\le n(n-1)/2$.  As an application of Theorem~\ref{thm:primitive-residual-cores},
we give a different proof of the bound $(n-1)^2$.  The argument only uses that the
residual core has trivial maximal subgroups.

\begin{corollary}
\label{cor:aperiodic-automata}
Every synchronizing automaton with aperiodic transition monoid satisfies the \v{C}ern\'y conjecture.
\end{corollary}

\begin{proof}
Suppose otherwise, and let $\A$ be a minimum-state counterexample among
synchronizing automata with aperiodic transition monoid.
The class of finite aperiodic monoids is closed under submonoids and homomorphic images.
Hence every proper quotient of $\A$ is aperiodic, and so is every quotient of $M(\A)$ in
the construction of the residual core.  Therefore the minimum-counterexample reduction
and Theorem~\ref{thm:primitive-residual-cores} apply inside the class of aperiodic
automata.
Let $\mathcal K$ be the resulting completely $0$-simple residual core and let
$e\in\mathcal K$ be a nonzero idempotent. The group $G_e=e\mathcal K e\setminus\{0\}$ is a subgroup of a homomorphic image of
$M(\A)$.  Since $M(\A)$ is aperiodic, $G_e=1$.
On the other hand, the proof of Theorem~\ref{thm:primitive-residual-cores} shows that
$G_e\ne1$, a contradiction.
\end{proof}

\section{Simple automata and the core head}
\label{ssec:simple-core-head}

In this section $\A$ is a strongly connected simple synchronizing automaton, and $\K$ is the unique nonzero $0$-minimal ideal of $\A^\star$.  As for minimum-state counterexamples, we call $\K$ the \emph{residual core} of $\A$, and its nonzero idempotents \emph{core idempotents}.  We study the ideal of $R(\A)$ spanned by $\K$ and its image modulo the Jacobson radical, the core head.  We describe the corners at the idempotents of $\K$, and
we show that every simple factor of the core head detects reset words.

\subsection{The core head}

Throughout this section we put $R:=R(\A)$, $J:=\operatorname{Jac}(R)$ and $B:=\langle\K\rangle_{\mathbb C}$.  By Proposition~\ref{prop:background}(i), $\A$ is semisimple.  Since $\Rad(\A^\star)=0$, we have $\K^2\ne0$, so $\K$ is completely $0$-simple.  We are in the setting of Section~\ref{sec:primitivecores} with $\tau=\nabla_Q$, which is an atom because $\A$ is simple, and with $N=\Syn(\A)$.  Thus $S=\A^\star$, $U_\tau=V$ and $J_\tau=\A^\star$.

Recall that the former rank of $\A$ is $r=\min\{\rk(w):w\notin\Syn(\A)\}$.  The nonzero elements of $\K$ have rank $r$.  Indeed, they are non-reset transformations, and every non-reset word generates a nonzero ideal of $\A^\star$, which contains $\K$, so its rank is at least the rank of the elements of $\K$.  In particular $|Qe|=r$ for every core idempotent $e$.

Since $\K$ is an ideal of $\A^\star$, $B$ is a two-sided ideal of $R$.  Its image in $R/J$ is the ideal
\[
R_{\K}:=(B+J)/J\simeq B/(B\cap J)
\]
of the semisimple algebra $R/J$.  We call $R_{\K}$ the \emph{core head} of $\A$.  For a core idempotent $e$ we write $\bar e$ for its image in $R/J$.

\begin{lemma}\label{lem:simple-corner}
Let $e$ be a core idempotent.  Then:
\begin{enumerate}[label=\textup{(\roman*)}]
\item $B=ReR$ and $VB=V$;
\item $Ve=\Aug_{\mathbb C}(Qe)$;
\item $eRe=eBe=\langle G_e\rangle_{\mathbb C}$, and restriction to $Ve$ is an isomorphism of $eRe$ onto the image of $\mathbb CG_e$ in $\End_{\mathbb C}(\Aug_{\mathbb C}(Qe))$;
\item $eRe$ is semisimple and $eJe=0$.
\end{enumerate}
\end{lemma}
\begin{proof}
(i) The ideal $\A^\star e\A^\star$ is nonzero and contained in $\K$, so it equals $\K$.  Taking linear spans gives $ReR=B$.  For distinct $p,q\in Qe$, Lemma~\ref{lem:root-cyclicity} gives $V=(\delta_p-\delta_q)B$, so $VB=V$.
(ii) For $x,y\in Q$ we have $(\delta_x-\delta_y)e=\delta_{xe}-\delta_{ye}\in\Aug_{\mathbb C}(Qe)$.  Conversely, $e$ fixes $Qe$ pointwise, so $\Aug_{\mathbb C}(Qe)=\Aug_{\mathbb C}(Qe)e\subseteq Ve$.
(iii) Since $e\in B$ and $B$ is an ideal, $eRe=eBe$.  As $B$ is spanned by $\K$, the corner $eBe$ is spanned by $e\K e=G_e\cup\{0\}$.  If $x\in eRe$ vanishes on $Ve$, then $Vx=Vex=0$, so $x=0$ because $R\le\End_{\mathbb C}(V)$.  Hence restriction to $Ve$ is injective on $eRe$.  By (ii) and Lemma~\ref{lem:local-permutation-action}, its image is spanned by the permutations of $Qe$ induced by $G_e$.
(iv) By (iii), $eRe$ is a quotient of $\mathbb CG_e$, which is semisimple by Maschke's theorem.  The ideal $eJe$ of $eRe$ is nilpotent, so $eJe=0$.
\end{proof}

\begin{proposition}\label{prop:simple-core-head}
Let $e$ be a core idempotent.  Then:
\begin{enumerate}[label=\textup{(\roman*)}]
\item $R_{\K}$ is semisimple and $R_{\K}=(R/J)\bar e(R/J)$; and $\bar e$ is full in $R_{\K}$;
\item $\bar eR_{\K}\bar e\simeq eRe$;
\item $B=R$ if and only if $J=0$.
\end{enumerate}
\end{proposition}
\begin{proof}
(i) Every ideal of a semisimple algebra is semisimple, and has an identity $c$.  Reducing $B=ReR$ modulo $J$ gives $R_{\K}=(R/J)\bar e(R/J)$.  Since $\bar e=c\bar ec$ and $(R/J)c\subseteq R_{\K}$, we get $R_{\K}=(R/J)c\,\bar e\,c(R/J)\subseteq R_{\K}\bar eR_{\K}$, so $\bar e$ is full.
(ii) By (i), $\bar eR_{\K}\bar e=\bar e(R/J)\bar e$, which is the image of $eRe$ in $R/J$.  The kernel of $eRe\to R/J$ is $eRe\cap J=eJe$, and $eJe=0$ by Lemma~\ref{lem:simple-corner}(iv).
(iii) If $J=0$, then $R$ is semisimple, so $R=B\oplus C$ for a two-sided ideal $C$ with $BC=0$.  By Lemma~\ref{lem:simple-corner}(i), $VC=VBC=0$, so $C=0$ and $B=R$.  Conversely, assume that $B=R$.  Then $1\in ReR$, so $1=\sum_i r_iea_i$ with $r_i,a_i\in R$.  For $j\in J$ we obtain
\[
j=1\cdot j\cdot1=\sum_{i,k}r_i\,e(a_ijr_k)e\,a_k=0,
\]
because $a_ijr_k\in J$ and $eJe=0$.  Thus $J=0$.
\end{proof}

Put $T:=VJ$, $H:=V/T$ and $h:=\dim_{\mathbb C}T$.  Since $J$ annihilates $H$, the module $H$ is an $R/J$-module, and hence an $R_{\K}$-module.

\begin{lemma}\label{lem:core-head-faithful}
Let $e$ be a core idempotent.  Then $Te=0$, and the quotient map $V\to H$ restricts to an isomorphism $Ve\to He$.  Moreover $HR_{\K}=H$, and $H$ is a faithful $R_{\K}$-module.
\end{lemma}
\begin{proof}
By Lemma~\ref{lem:simple-corner}, $B=ReR$, $V=VB$ and $eJe=0$.  Hence $BJB\subseteq R(eJe)R=0$ and $BJe\subseteq R(eJe)=0$.  It follows that
\[
TB=VBJB=0,
\qquad
Te=VBJe=0.
\]
The second identity shows that $Ve\to He$ is injective, and it is onto because $V\to H$ is onto.  The identity $VB=V$ gives $HR_{\K}=H$.  Let $b\in B$, and assume that its class $\bar b\in R_{\K}$ acts as zero on $H$, that is, $Vb\subseteq T$.  Then $VbB\subseteq TB=0$, so $bB=0$ because $R$ acts faithfully on $V$.  Hence $\bar bR_{\K}=0$.  Since $R_{\K}$ has an identity, $\bar b=0$.
\end{proof}

We also use the following criterion for permutation modules.

\begin{lemma}\label{lem:affine-simple-augmentation}
Let a finite group $G$ act transitively on a finite set $F$ with $|F|\ge2$.  Put $W:=\Aug_{\mathbb C}(F)$ and let $A_G$ be the image of $\mathbb CG$ in $\End_{\mathbb C}(W)$.  The following are equivalent:
\begin{enumerate}[label=\textup{(\roman*)}]
    \item $A_G$ is a simple algebra;
    \item $W$ is an irreducible $\mathbb CG$-module;
    \item $G$ is $2$-transitive on $F$.
\end{enumerate}
If they hold, then $A_G=\End_{\mathbb C}(W)$.
\end{lemma}
\begin{proof}
Let $\pi$ be the permutation character of $G$ on $F$.  Then $\psi:=\pi-1_G$ is the character of $W$.  By Burnside's lemma, $\langle\pi,1_G\rangle$ is the number of orbits of $G$ on $F$, and $\langle\pi,\pi\rangle$ is the number of orbits of $G$ on $F\times F$.  Since $G$ is transitive, $\langle\psi,1_G\rangle=0$ and $\langle\psi,\psi\rangle=\langle\pi,\pi\rangle-1$.  Hence $W$ is irreducible if and only if $G$ has exactly two orbits on $F\times F$, that is, if and only if $G$ is $2$-transitive.  This proves (ii)$\Leftrightarrow$(iii).

If $W$ is irreducible, then $A_G=\End_{\mathbb C}(W)$ by Burnside's theorem.  This proves (ii)$\Rightarrow$(i), and the final assertion of the lemma.

Assume (i).  By Maschke's theorem $W\simeq X_1^{\oplus a_1}\oplus\cdots\oplus X_t^{\oplus a_t}$ with pairwise nonisomorphic irreducible modules $X_j$, and $A_G\simeq\prod_{j=1}^t\End_{\mathbb C}(X_j)$.  Since $A_G$ is simple, $t=1$.  Write $W\simeq X^{\oplus a}$, and let $\chi$ be the character of $X$, so that $\pi=1_G+a\chi$.  By Burnside's lemma $\sum_{g\in G}|\operatorname{Fix}_F(g)|=|G|$, and the identity fixes $|F|\ge2$ points.  Hence some $g\in G$ has no fixed point, and $0=\pi(g)=1+a\chi(g)$.  Thus $\chi(g)=-1/a$ is a rational algebraic integer, hence an integer, and $a=1$.  So $W=X$ is irreducible, which is (ii).
\end{proof}

Write $R_{\K}\simeq\prod_{i=1}^k\mathbb M_{m_i}(\mathbb C)$, and let $c_i$ be the central idempotent of the $i$-th factor.  For a core idempotent $e$ we put $\bar e_i:=c_i\bar e$, and we let $d_i$ be the rank of $\bar e_i$ as a matrix in $\mathbb M_{m_i}(\mathbb C)$.

\begin{corollary}\label{cor:simple-local-global-factors}
Let $e$ be a core idempotent.  Then there are integers $t_i\ge1$ such that $H\simeq\bigoplus_i(\mathbb C^{m_i})^{\oplus t_i}$ as an $R_{\K}$-module and $He\simeq\bigoplus_i(\mathbb C^{d_i})^{\oplus t_i}$ as an $\bar eR_{\K}\bar e$-module.  Hence
\begin{equation}\label{eq:core-head-dimensions}
n-1-h=\sum_i m_it_i,
\qquad
r-1=\sum_i d_it_i,
\qquad
1\le t_i\le d_i\le m_i.
\end{equation}
Moreover $eRe\simeq\prod_i\mathbb M_{d_i}(\mathbb C)$, and $d_i$, $t_i$ are the dimension and the multiplicity of the $i$-th irreducible constituent of the $\mathbb CG_e$-module $\Aug_{\mathbb C}(Qe)$.  Finally, $R_{\K}$ is simple if and only if $eRe$ is simple.  If $G_e\ne1$, this happens if and only if $G_e$ is $2$-transitive on $Qe$.
\end{corollary}
\begin{proof}
By Lemma~\ref{lem:core-head-faithful}, $H$ is a faithful unital module over the semisimple algebra $R_{\K}$, so every simple factor occurs in $H$.  This gives the decomposition of $H$ with $t_i\ge1$.  Since $\bar e$ is full in $R_{\K}$, each $\bar e_i$ is nonzero.  After conjugation in $\mathbb M_{m_i}(\mathbb C)$ we may write $\bar e_i=\operatorname{diag}(I_{d_i},0)$.  Then $\bar e_i\mathbb M_{m_i}(\mathbb C)\bar e_i\simeq\mathbb M_{d_i}(\mathbb C)$ and $\mathbb C^{m_i}\bar e_i\simeq\mathbb C^{d_i}$.  With Proposition~\ref{prop:simple-core-head}(ii), this proves the description of $eRe$ and of $He$.

By Lemma~\ref{lem:core-head-faithful}, $He\simeq Ve=\Aug_{\mathbb C}(Qe)$.  By \eqref{eq:local-root-cyclicity}, this module is cyclic over $eRe$.  A module $(\mathbb C^{d_i})^{\oplus t_i}$ over $\mathbb M_{d_i}(\mathbb C)$ is cyclic only if $t_i\le d_i$.  Taking dimensions gives \eqref{eq:core-head-dimensions}.  By Lemma~\ref{lem:simple-corner}(iii), $eRe$ is the image of $\mathbb CG_e$ in $\End_{\mathbb C}(\Aug_{\mathbb C}(Qe))$.  By Maschke's theorem, its simple factors correspond to the distinct irreducible constituents of $\Aug_{\mathbb C}(Qe)$, with the dimensions and multiplicities above.
Since $\bar e$ is full, $R_{\K}$ is simple if and only if $\bar eR_{\K}\bar e\simeq eRe$ is simple.  If $G_e\ne1$, then $G_e$ is transitive on $Qe$ by Proposition~\ref{prop:primitive-local-action}, and Lemma~\ref{lem:affine-simple-augmentation} applies.
\end{proof}

Let $c_{\K}$ be the identity of $R_{\K}$.  Since $R/J$ is semisimple, $R/J=R_{\K}\times C$ for an ideal $C$.  Hence $c_{\K}$ is a central idempotent of $R/J$, and $x\mapsto xc_{\K}$ is an algebra homomorphism $R/J\to R_{\K}$.  For each $i$ let $\varpi_i:R_{\K}\to\mathbb M_{m_i}(\mathbb C)$ be the projection onto the $i$-th factor.  We define the algebra homomorphism
\[
\psi_i:R\longrightarrow\mathbb M_{m_i}(\mathbb C),
\qquad
\psi_i(x):=\varpi_i\bigl((x+J)c_{\K}\bigr).
\]
For a word $w$ we write $\psi_i(w)$ for $\psi_i$ applied to the image of $w$ in $R$.  Since $B$ maps onto $R_{\K}$ and $\K$ spans $B$, the set $\psi_i(\K)$ spans $\mathbb M_{m_i}(\mathbb C)$.

\begin{corollary}\label{cor:simple-block-detects-reset}
For every $i$ and every word $w$, $\psi_i(w)=0$ if and only if $w\in\Syn(\A)$.  In other words, every simple factor of the core head detects reset words.
\end{corollary}
\begin{proof}
A reset word acts as zero on $V$, so $\psi_i(w)=0$ for $w\in\Syn(\A)$.  Suppose that $w$ is not reset and $\psi_i(w)=0$.  The ideal $\A^\star w\A^\star$ is nonzero, so it contains $\K$.  Hence every $k\in\K$ can be written $k=awb$ with $a,b\in\A^\star$, and $\psi_i(k)=\psi_i(a)\psi_i(w)\psi_i(b)=0$.  This is impossible, because $\psi_i(\K)$ spans $\mathbb M_{m_i}(\mathbb C)$.
\end{proof}

\subsection{Simple synchronized algebras}\label{ssec:simplealg-quotients}

In this subsection, up to Remark~\ref{rem:quasisimple-simplealg}, $\A$ is an arbitrary
synchronizing automaton.  We first show that a simple synchronized algebra does not see
proper congruences.  If
$R(\A)\simeq\mathbb{M}_d(\mathbb C)$, we denote by $W$ the unique simple right
$R(\A)$-module and we put $E:=\Hom_{R(\A)}(W,V)$.  We use two facts on modules over
$\mathbb M_d(\mathbb C)$.  Every right module over $\mathbb M_d(\mathbb C)$ is a direct sum
of copies of $W$, since $\mathbb M_d(\mathbb C)$ is semisimple and $W$ is its only simple
module up to isomorphism \cite[Chapter~1, \S3]{Lam91}.  Moreover
$\End_{R(\A)}(W)=\mathbb C$ by Schur's lemma, since $\mathbb C$ is algebraically closed.

\begin{lemma}\label{lem:simplealg-multiplicity}
Assume that $R(\A)\simeq \mathbb{M}_d(\mathbb C)$.  The evaluation map $\Phi:W\otimes_{\mathbb C}E\to V$, $w\otimes f\longmapsto f(w)$, is an isomorphism of right $R(\A)$-modules, where $R(\A)$ acts on the $W$-factor.  In particular, if $k:=\dim_{\mathbb C}E$, then $n-1=dk$, and every $u\in\A^\star$ acts on $V\simeq W\otimes E$ as $X(u)\otimes 1_E$ for a uniquely determined $X(u)\in\End_{\mathbb C}(W)$.
\end{lemma}
\begin{proof}
The map $\Phi$ is a homomorphism of right $R(\A)$-modules.  Write $V=W_1\oplus\cdots\oplus W_k$ with $W_j\simeq W$, and fix isomorphisms $\iota_j:W\to W_j$.  By Schur's lemma $E=\Hom_{R(\A)}(W,V)$ has basis $\iota_1,\dots,\iota_k$.  In this basis $\Phi(w\otimes\iota_j)=\iota_j(w)$, so $\Phi$ maps $W\otimes\iota_j$ isomorphically onto $W_j$, and $\Phi$ is an isomorphism.  Comparing dimensions gives $n-1=dk$.  Finally, $u$ acts on $W$ by some $X(u)\in\End_{\mathbb C}(W)$, and $\Phi(wu\otimes f)=f(wu)=f(w)u$, so $u$ acts on $W\otimes E$ as $X(u)\otimes1_E$.  The operator $X(u)$ is unique because $E\ne0$.
\end{proof}

\begin{lemma}
\label{lem:simplealg-submodules}
Assume that $R(\A)\simeq \mathbb{M}_d(\mathbb C)$.  Every right $R(\A)$-submodule $U\le W\otimes E$ is of the form $U=W\otimes E_U$ for a unique subspace $E_U\le E$.
\end{lemma}
\begin{proof}
Identify $V$ with $W\otimes E$ through $\Phi$.  Put $E_U:=\Hom_{R(\A)}(W,U)$, a subspace of $E$.  Since $U$ is a direct sum of copies of $W$, it is the sum of the images of the maps in $E_U$, that is $U=W\otimes E_U$.  If $U=W\otimes E'$ for a subspace $E'\le E$, then $\Hom_{R(\A)}(W,W\otimes E')=E'$ by Schur's lemma, so $E'=E_U$.
\end{proof}

\begin{proposition}
\label{prop:simplealg-reset-language}
Assume that $R(\A)\simeq \mathbb{M}_d(\mathbb C)$, and let $\sigma\in\Cong(\A)$ be nontrivial and proper.  Then $\Syn(\A/\sigma)=\Syn(\A)$ as languages over $\Sigma$.
\end{proposition}
\begin{proof}
The vertical module $U_\sigma$ is invariant under $\A^\star$, and hence
under its linear span $R(\A)$.  By
Lemma~\ref{lem:simplealg-submodules}, $U_\sigma=W\otimes E_\sigma$ for some subspace $E_\sigma\le E$.  Since $\sigma\ne\Delta_Q$,
$U_\sigma\ne0$, and therefore $E_\sigma\ne0$.  Since $\sigma\ne\nabla_Q$, we have $V/U_\sigma\simeq\Aug_{\mathbb C}(Q/\sigma)\ne0$, so
$U_\sigma\ne V$ and $E_\sigma\ne E$.
Let $u\in\Syn(\A/\sigma)$.  The map $\Pi_\sigma$ identifies
$V/U_\sigma$ with $\Aug_{\mathbb C}(Q/\sigma)$ as a
$\Sigma^*$-module.  Thus Lemma~\ref{lem:zeroaction}, applied to the
quotient automaton, shows that the induced action of $u$ on
$V/U_\sigma$ is zero.  By Lemma~\ref{lem:simplealg-multiplicity}, under the
natural identification $V/U_\sigma \simeq (W\otimes E)/(W\otimes E_\sigma) \simeq W\otimes(E/E_\sigma)$, this induced operator is $X(u)\otimes1_{E/E_\sigma}$. As $E/E_\sigma\ne0$, its vanishing forces $X(u)=0$.  Hence $u$ acts as zero on $V$,
and $u\in\Syn(\A)$ by Lemma~\ref{lem:zeroaction}.  The reverse inclusion holds because a reset word of
$\A$ resets every quotient.
\end{proof}

\begin{corollary}
\label{cor:minimal-simplealg-simple}
Let $\A$ be a counterexample to the \v{C}ern\'y conjecture with the minimum number of states.  If $\A$ has simple algebra, then $\A$ is simple.
\end{corollary}
\begin{proof}
A minimum-state counterexample is strongly connected.  Suppose that $\A$ is
not simple.  Choose a maximal proper congruence $\Delta_Q\subsetneq\theta\subsetneq\nabla_Q$. Congruences of $\A/\theta$ correspond to congruences of $\A$ containing
$\theta$. Maximality therefore makes $\A/\theta$ simple.  It is strongly
connected, synchronizing, and has $m:=|Q/\theta|<n$ states.  By the minimality of $\A$, the quotient satisfies the \v{C}ern\'y
conjecture, and hence has a reset word $u$ with $|u|\le(m-1)^2\le(n-2)^2$. By Proposition~\ref{prop:simplealg-reset-language}, $u\in\Syn(\A)$, contradicting that $\A$ is a counterexample.
\end{proof}

\begin{remark}\label{rem:quasisimple-simplealg}
In particular, no minimum-state counterexample is quasi-simple with simple algebra.  We do not know whether a quasi-simple automaton can have simple algebra; the automata of Example~\ref{ex:balanced-cuts} do not.
\end{remark}

\begin{corollary}\label{cor:simple-simplealg-fullmatrix}
Let $\A$ be a strongly connected simple synchronizing automaton.  If $R(\A)$ is simple, then $\A$ is irreducible.  Equivalently, $R(\A)=\End_{\mathbb C}(\Aug_{\mathbb C}(Q))\simeq \mathbb{M}_{n-1}(\mathbb C)$.
\end{corollary}
\begin{proof}
A simple algebra has zero Jacobson radical.  Hence $B=R$ and $R_{\K}=R$ by
Proposition~\ref{prop:simple-core-head}.  Write
$R\simeq \mathbb{M}_m(\mathbb C)$ and $V\simeq(\mathbb C^m)^{\oplus t}$.  For a nonzero
core idempotent $e$, the corner $eRe$ is simple.  As an $eRe$-module, $Ve$ is then a direct sum of $t$ copies of a simple module.  If
$G_e\ne1$, Corollary~\ref{cor:simple-local-global-factors} makes the local action
$2$-transitive, so $Ve=\Aug_{\mathbb C}(Qe)$ is irreducible and $t=1$.  If $G_e=1$, then
$r=2$ by Proposition~\ref{prop:primitive-local-action}, so $Ve$ is one-dimensional and
again $t=1$.
Thus $n-1=m$ and $R=\End_{\mathbb C}(V)$.
\end{proof}

\begin{corollary}
\label{cor:simplealg-refinement}
Let $\A$ be a minimum-state counterexample such that $R(\A)$ is simple, let $\K$ be its residual core and let $r$ be its former rank.  Then:
\begin{enumerate}[label=\textup{(\roman*)}]
\item $\A$ is simple and irreducible, that is $R(\A)=\End_{\mathbb C}(V)\simeq\mathbb{M}_{n-1}(\mathbb C)$;
\item for every nonzero idempotent $e\in\K$, the local group $G_e$ acts $2$-transitively on $Qe$, and $eR(\A)e\simeq\mathbb{M}_{r-1}(\mathbb C)$.
\end{enumerate}
\end{corollary}
\begin{proof}
(i) By Corollary~\ref{cor:minimal-simplealg-simple}, $\A$ is simple, and by
Corollary~\ref{cor:simple-simplealg-fullmatrix},
$R(\A)=\End_{\mathbb C}(V)\simeq\mathbb{M}_{n-1}(\mathbb C)$.
(ii) Since $R(\A)$ is simple, $\operatorname{Jac}(R(\A))=0$, and
Proposition~\ref{prop:simple-core-head} gives $R_{\K}=R(\A)$, which is simple.  By
Theorem~\ref{thm:primitive-residual-cores}, $G_e\ne1$, so
Corollary~\ref{cor:simple-local-global-factors} makes the local action $2$-transitive.
Then $\Aug_{\mathbb C}(Qe)$ is irreducible.  Since $\A$ is simple, $|Qe|=r$, and thus
$eR(\A)e\simeq\mathbb{M}_{r-1}(\mathbb C)$.
\end{proof}

\section{Length bounds for simple automata}\label{sec:simple-metric}

\subsection{Two annihilation lemmas}

In this subsection we work in the setting of Section~\ref{sec:primitivecores}.  Thus $\tau$ is an atom of $\Cong(\A)$, $\Syn(\A)\subseteq N\subseteq I(\tau)$ and $S=M(\A)/N$.  Moreover, $\K\subseteq J_\tau$ is a nonzero completely $0$-simple ideal of $S$, and $r$ is the common rank of the nonzero elements of $\K$ (Lemma~\ref{lem:core-constant-rank}).  Recall from Lemma~\ref{lem:green-in-core} that every $\mathcal L$-class of $\K\setminus\{0\}$ contains an idempotent, and that $\mathcal L$-equivalent elements have the same image.

Let $P_\tau$ be the number of unordered pairs of distinct $\tau$-equivalent states.  A \emph{$\tau$-packing} is a family of $r$-subsets of $Q$, each contained in a $\tau$-class, such that two distinct members share at most one point.  Let $D_\tau$ be the maximum size of a $\tau$-packing.  Each member contains $\binom r2$ pairs of $\tau$-equivalent states, and no pair lies in two members, so
\[
D_\tau\le P_\tau\Big/\binom r2.
\]
For $\tau=\nabla_Q$ we write $D(2,r,n):=D_{\nabla_Q}$.  Thus $D(2,r,n)$ is the maximum number of $r$-subsets of $Q$ such that two distinct members share at most one point, and $D(2,r,n)\le n(n-1)/(r(r-1))$.

\begin{lemma}\label{lem:kill-criterion}
Let $y\in\K\setminus\{0\}$ and let $w$ be a word.  The following are equivalent:
\begin{enumerate}[label=\textup{(\roman*)}]
\item $yw=0$ in $S$;
\item $w$ is constant on $Qy$;
\item $w$ merges two distinct points of $Qy$.
\end{enumerate}
\end{lemma}
\begin{proof}
(i)$\Rightarrow$(ii).  Let $f\in\K$ be an idempotent with $f\mathrel{\mathcal L}y$.  Then $Qf=Qy$, and $f=cy$ for some $c\in S^1$.  Hence $fw=c(yw)$ lies in $N\subseteq I(\tau)$, so $fw$ is constant on every $\tau$-class.  The set $Qy$ lies in one $\tau$-class, because $y\in J_\tau$, and $f$ fixes it pointwise.  So for $p,q\in Qy$ we get $pw=p(fw)=q(fw)=qw$.
(ii)$\Rightarrow$(iii) holds because $|Qy|=r\ge2$.
(iii)$\Rightarrow$(i).  We have $|Qyw|<r$.  Since $yw\in\K$, Lemma~\ref{lem:core-constant-rank} gives $yw=0$.
\end{proof}

In particular, whether a word annihilates $y\in\K\setminus\{0\}$ depends only on the image $Qy$.  The next lemma is a relative version of the packing argument of \cite[Proposition~5]{Rodaro19}.

\begin{lemma}\label{lem:simple-core-packing}
Every $x\in\K\setminus\{0\}$ is annihilated in $S$ by a word of length at most $D_\tau$.
\end{lemma}
\begin{proof}
Let $z=a_1\cdots a_\ell$ be a shortest word with $xz=0$ in $S$.  For $0\le j<\ell$ put $x_j:=xa_1\cdots a_j$ and $F_j:=Qx_j$.  Then $x_j\in\K\setminus\{0\}$ by the minimality of $z$, so $|F_j|=r$, and $F_j$ lies in one $\tau$-class because $x_j\in J_\tau$.

Fix $j$.  The word $a_{j+1}\cdots a_\ell$ annihilates $x_j$, so by Lemma~\ref{lem:kill-criterion} it merges every pair of points of $F_j$.  A word $v$ with $|v|<\ell-j$ merges no pair of points of $F_j$: otherwise $x_jv=0$ by Lemma~\ref{lem:kill-criterion}, and $a_1\cdots a_jv$ would be a shorter word annihilating $x$.  Hence, for every pair of distinct points of $F_j$, the shortest words merging it have length exactly $\ell-j$.
It follows that $|F_i\cap F_j|\le1$ for $i\ne j$.  Thus $F_0,\dots,F_{\ell-1}$ are $\ell$ distinct members of a $\tau$-packing, and $\ell\le D_\tau$.
\end{proof}

The following rank descent should be compared with \cite[Proposition~6]{Rodaro19}.  For a matrix $X\in\mathbb M_m(\mathbb C)$ we write $\rank X$ for its rank.

\begin{lemma}\label{lem:rank-descent}
Let $\ell_0\ge0$ be such that every $x\in\K\setminus\{0\}$ is annihilated in $S$ by a word of length at most $\ell_0$.  Let $\phi:S\to\mathbb M_m(\mathbb C)$ be a morphism of monoids with zero such that $\phi(\K)$ spans $\mathbb M_m(\mathbb C)$ and $\phi(y)\ne0$ for every $y\in J_\tau\setminus\{0\}$.  Then all the matrices $\phi(k)$ with $k\in\K\setminus\{0\}$ have the same rank $d\ge1$, and every $y\in J_\tau$ is annihilated in $S$ by a word of length at most $\lfloor\rank\phi(y)/d\rfloor\ell_0$.
\end{lemma}
\begin{proof}
Two nonzero elements $k,k'\in\K$ satisfy $k=ak'b$ for some $a,b\in S^1$, so $\rank\phi(k)\le\rank\phi(k')$, and by symmetry the ranks are equal.  They are positive because $\K\subseteq J_\tau$.

Let $y\in J_\tau\setminus\{0\}$ and put $A:=\phi(y)$.  We find a word $z_1$ with $|z_1|\le\ell_0$ and
\begin{equation}\label{eq:rank-step}
\rank\phi(yz_1)\le\rank A-d.
\end{equation}
Since $\phi(\K)$ spans $\mathbb M_m(\mathbb C)$ and $A\ne0$, there is $k\in\K$ with $\phi(k)A\ne0$.  Then $x:=ky$ is a nonzero element of $\K$, because $\phi(x)=\phi(k)A\ne0$, and by hypothesis there is $z_1$ with $|z_1|\le\ell_0$ and $xz_1=0$.  Put $M:=\mathbb M_m(\mathbb C)$, and recall that the left ideal $MX$ has dimension $m\cdot\rank X$.  Right multiplication by $\phi(z_1)$ maps $MA$ onto $MA\phi(z_1)$, and it vanishes on $M\phi(x)=M\phi(k)A\subseteq MA$, because $\phi(x)\phi(z_1)=\phi(xz_1)=0$.  Hence $\rank(A\phi(z_1))\le\rank A-\rank\phi(x)=\rank A-d$, which is \eqref{eq:rank-step}.
Since $M\phi(x)\subseteq MA$, we also have $\rank A\ge d$, so every nonzero element of $J_\tau$ has rank at least $d$.  Since $yz_1\in J_\tau$, we can apply \eqref{eq:rank-step} again as long as the product is nonzero.  Each step costs at most $\ell_0$ letters and lowers the rank by at least $d$, so we reach $0$ after at most $\lfloor\rank A/d\rfloor$ steps.
\end{proof}

\subsection{Bounds in terms of the former rank}\label{ssec:former-rank-bounds}

From now on, $\A$ is a strongly connected simple synchronizing automaton, $\K$ is its residual core, and we use the notation of Section~\ref{ssec:simple-core-head}.  We are in the setting of the previous subsection with $\tau=\nabla_Q$, $N=\Syn(\A)$, $S=\A^\star$ and $J_\tau=\A^\star$.  As in Section~\ref{ssec:simple-core-head}, $r$ is the former rank of $\A$, which is also the rank of the nonzero elements of $\K$.  Let $\Lambda:=\{Qx:x\in\K\setminus\{0\}\}$ be the set of images of the nonzero elements of $\K$.

\begin{lemma}\label{prop:simple-core-images-metric}
Every $x\in\K\setminus\{0\}$ is annihilated in $\A^\star$ by a word of length at most $|\Lambda|$.
\end{lemma}
\begin{proof}
Let $z=a_1\cdots a_\ell$ be a shortest word with $xz=0$, and put $F_j:=Qxa_1\cdots a_j\in\Lambda$ for $0\le j<\ell$.  Suppose that $F_i=F_j$ with $i<j$.  By Lemma~\ref{lem:kill-criterion}, the word $a_{j+1}\cdots a_\ell$ is constant on $F_j=F_i$, so it annihilates $xa_1\cdots a_i$.  Then $a_1\cdots a_ia_{j+1}\cdots a_\ell$ is a shorter word annihilating $x$, a contradiction.  Hence the sets $F_0,\dots,F_{\ell-1}$ are distinct, and $\ell\le|\Lambda|$.
\end{proof}

\begin{proposition}\label{prop:simple-dynamic-factor-killing}
For every $i$,
\begin{equation}\label{eq:simple-dynamic-factor-killing}
\rt(\A)\le\left\lfloor\frac{m_i}{d_i}\right\rfloor\min\{D(2,r,n),|\Lambda|\}.
\end{equation}
\end{proposition}
\begin{proof}
Let $\phi:\A^\star\to\mathbb M_{m_i}(\mathbb C)$ be the restriction of $\psi_i$.  It is a morphism of monoids with zero, $\phi(\K)$ spans $\mathbb M_{m_i}(\mathbb C)$, and $\phi(y)\ne0$ for $y\ne0$ by Corollary~\ref{cor:simple-block-detects-reset}.  The rank of $\phi(e)$ is $d_i$ for a core idempotent $e$.  By Lemmas~\ref{lem:simple-core-packing} and~\ref{prop:simple-core-images-metric}, Lemma~\ref{lem:rank-descent} applies with $\ell_0=\min\{D(2,r,n),|\Lambda|\}$.  We apply it to the identity $1\in\A^\star$, whose image $\phi(1)$ is the identity matrix, of rank $m_i$.  We obtain a word of the required length which is $0$ in $\A^\star$, that is, a reset word.
\end{proof}

\begin{corollary}\label{cor:simple-former-rank-sharp}
Let $h=\dim_{\mathbb C}(V\operatorname{Jac}(R(\A)))$.  Then
\[
\rt(\A)\le\left\lfloor\frac{n-1-h}{r-1}\right\rfloor D(2,r,n)\le\left\lfloor\frac{n-1}{r-1}\right\rfloor\frac{n(n-1)}{r(r-1)}.
\]
\end{corollary}
\begin{proof}
By \eqref{eq:core-head-dimensions}, $n-1-h=\sum_im_it_i$ and $r-1=\sum_id_it_i$ with $t_i\ge1$.  A quotient of two sums of positive numbers is at least the smallest of the quotients of the terms.  Hence $m_i/d_i=m_it_i/(d_it_i)\le(n-1-h)/(r-1)$ for some $i$, and Proposition~\ref{prop:simple-dynamic-factor-killing} gives the first inequality.  The second follows from $h\ge0$ and $D(2,r,n)\le n(n-1)/(r(r-1))$.
\end{proof}

\begin{theorem}\label{thm:simple-former-rank-bound}
Let $\A$ be a strongly connected simple synchronizing automaton with $n$ states and former rank $r$.  Then
\begin{equation}\label{eq:simple-former-rank-bound}
\rt(\A)\le\frac{n(n-1)^2}{r(r-1)^2}.
\end{equation}
\end{theorem}
\begin{proof}
Drop the floor in Corollary~\ref{cor:simple-former-rank-sharp}.
\end{proof}

\begin{corollary}\label{cor:simple-local-length}
If $R_{\K}$ is not simple, then $r\ge3$ and $\rt(\A)\le n(n-1)^2/12$.  Moreover, if $\A$ is a minimum-state counterexample, then $n>r(r-1)^2$, whether or not $R_{\K}$ is simple.
\end{corollary}
\begin{proof}
If $R_{\K}$ is not simple, it has at least two simple factors, and $t_i\ge1$ for each of them.  So $r-1=\sum_id_it_i\ge2$.  The function $x\mapsto x(x-1)^2$ is increasing for $x\ge2$, so Theorem~\ref{thm:simple-former-rank-bound} gives $\rt(\A)\le n(n-1)^2/12$.  If $n\le r(r-1)^2$, then Theorem~\ref{thm:simple-former-rank-bound} gives $\rt(\A)\le(n-1)^2$, so $\A$ is not a counterexample.
\end{proof}

\begin{lemma}\label{lem:local-constituents-faithful}
Let a finite group $G$ act faithfully and primitively on a finite set $F$, and let $X$ be a nontrivial irreducible constituent of $\Aug_{\mathbb C}(F)$.  Then $X$ is a faithful $\mathbb CG$-module.
\end{lemma}
\begin{proof}
Fix $x\in F$, and let $G_x$ be its stabilizer.  Since $X$ occurs in $\mathbb CF\simeq\operatorname{Ind}_{G_x}^G(1)$, Frobenius reciprocity gives a vector $0\ne v\in X$ fixed by $G_x$.  Let $N\unlhd G$ be the kernel of the action on $X$, and assume that $N\ne1$.  The $N$-orbits on $F$ form a $G$-invariant partition.  They are not singletons, since $G$ acts faithfully, so $N$ is transitive by primitivity.  Hence $G=NG_x$.  Since $N$ fixes $X$ pointwise and $G_x$ fixes $v$, the group $G$ fixes $v$.  This is impossible, because $X$ is irreducible and nontrivial.
\end{proof}

\begin{corollary}\label{cor:simple-centerfree-bound}
Let $e$ be a core idempotent with $G_e\ne1$ and $Z(G_e)=1$, and assume that $R_{\K}$ is not simple.  Then $r\ge5$ and $\rt(\A)\le n(n-1)^2/80$.
\end{corollary}
\begin{proof}
By Proposition~\ref{prop:primitive-local-action}, $G_e$ acts faithfully and primitively on $Qe$.  Since $G_e$ is transitive on $Qe$, the trivial module is not a constituent of $\Aug_{\mathbb C}(Qe)$.  By Lemma~\ref{lem:local-constituents-faithful}, every irreducible constituent of $\Aug_{\mathbb C}(Qe)$ is faithful.  A faithful one-dimensional representation would make $G_e$ abelian, which is impossible because $G_e\ne1$ and $Z(G_e)=1$.  Hence $d_i\ge2$ for every $i$.  Since $R_{\K}$ has at least two simple factors, $r-1=\sum_id_it_i\ge4$.  As $5\cdot4^2=80$, Theorem~\ref{thm:simple-former-rank-bound} gives the bound.
\end{proof}

\subsection{Former rank two}

\begin{corollary}\label{cor:simple-rank-two-head}
Assume that $\A$ has former rank $2$.  Then the residual local groups are trivial or isomorphic to $C_2$, and
\begin{equation}\label{eq:rank-two-core-head}
R_{\K}\simeq\mathbb M_d(\mathbb C),
\qquad
H\simeq\mathbb C^d,
\qquad
d=n-1-h.
\end{equation}
Moreover $\A$ is irreducible if and only if $J=0$, if and only if $T=0$.  In this case $d=n-1$.
\end{corollary}
\begin{proof}
Let $e$ be a core idempotent.  Then $|Qe|=r=2$, and the second identity in \eqref{eq:core-head-dimensions} reads $1=\sum_id_it_i$.  Hence the core head has a single simple factor, with $d_1=t_1=1$.  This gives \eqref{eq:rank-two-core-head}, by the first identity in \eqref{eq:core-head-dimensions}.  The local group acts faithfully on the two-point set $Qe$, so it is trivial or $C_2$.
If $J=0$, then $B=R$ by Proposition~\ref{prop:simple-core-head}(iii), so $R=R_{\K}\simeq\mathbb M_{n-1}(\mathbb C)$ and $R=\End_{\mathbb C}(V)$.  Conversely, if $\A$ is irreducible, then $R=\End_{\mathbb C}(V)$ is simple, so $J=0$.  Finally, $T=VJ$ vanishes if and only if $J=0$, because $R$ acts faithfully on $V$.
\end{proof}

\begin{definition}\label{def:E2}
Let $\mathcal E_2$ be the class of strongly connected simple synchronizing automata of former rank $2$ whose residual local groups are isomorphic to $C_2$.
\end{definition}

By Corollary~\ref{cor:simple-rank-two-head}, the core head of an automaton in $\mathcal E_2$ is a full matrix algebra acting on $H$, and the automaton is irreducible if and only if $J=0$.

\begin{remark}\label{rem:E2-not-irreducible}
Not every automaton in $\mathcal E_2$ is irreducible.  The automaton of Example~\ref{ex:simple-not-algebra-ss} is strongly connected and simple, the idempotent $b$ has rank $2$ and image $\{0,1\}$, and $bab$ is reset, so the former rank is $2$.  The idempotent $b$ lies in the residual core $\K$: if $x=sbt\in\K\setminus\{0\}$ and $xyx=x$ with $y\in\K$, then $g:=btysb\in\K$ is nonzero, it permutes $Qb$, and a power of $g$ equals $b$.  The word $ba^2b$ maps $0\mapsto1$ and $1\mapsto0$, and $(ba^2b)^2=b$, so the residual local group at $b$ is $C_2$.  Hence the automaton belongs to $\mathcal E_2$, while $\operatorname{Jac}(R(\A))\ne0$.
\end{remark}

\begin{corollary}\label{cor:E2-defect-bound}
Let $\A\in\mathcal E_2$ have $n$ states, and put $d:=\dim_{\mathbb C}(V/V\operatorname{Jac}(R(\A)))$.  Then $\rt(\A)\le d\binom n2$.  In particular, if $d\le(n-1)/4$, then $\rt(\A)\le n(n-1)^2/8$.
\end{corollary}
\begin{proof}
By Corollary~\ref{cor:simple-rank-two-head} the core head is $\mathbb M_d(\mathbb C)$, and a core idempotent has rank one in it.  Proposition~\ref{prop:simple-dynamic-factor-killing} gives $\rt(\A)\le d\,D(2,2,n)=d\binom n2$.
\end{proof}

\begin{remark}\label{rem:critical-E2}
The \v{C}ern\'y automata and the eight sporadic automata with reset threshold $(n-1)^2$ listed in \cite[Section~2.9]{Cardoso14} belong to $\mathcal E_2$, and so do all the automata with $3\le n\le6$ states and reset threshold $(n-1)^2$ found in \cite{DonZantemaBondt}; in both cases this is a direct computation.  For the \v{C}ern\'y automaton on $\mathbb Z/n\mathbb Z$, where $a$ maps $q$ to $q+1$ and $b$ maps $0$ to $1$ and fixes the other states, each letter merges at most one pair, so the former rank is $2$.  The images of rank two form a translation invariant set, and if $\{0,j\}$ is one of them with $j\ge2$, then so is $\{0,j\}ba^{n-1}=\{0,j-1\}$.  Hence $\{0,m\}$ is an image, with $m=\lfloor n/2\rfloor$, and $a^m$ (if $n=2m$) or $a^{m+1}ba^{n-1}$ (if $n=2m+1$) interchanges $0$ and $m$.  In particular, none of these automata satisfies the fixed point condition.
\end{remark}

\section{Cyclic local groups and a quasi-simple family}\label{sec:cyclotomic}

\subsection{Cyclotomic structure and incidence bounds}

In this subsection $\A$ is a strongly connected simple synchronizing automaton with residual core $\K$, and we use the notation of Section~\ref{ssec:simple-core-head}.  We work with the rational versions of the objects defined there:
\[
V_{\mathbb Q}:=\Aug_{\mathbb Q}(Q),\quad R_{\mathbb Q}:=R_{\mathbb Q}(\A),\quad J_{\mathbb Q}:=\operatorname{Jac}(R_{\mathbb Q}),\quad T_{\mathbb Q}:=V_{\mathbb Q}J_{\mathbb Q},\quad H_{\mathbb Q}:=V_{\mathbb Q}/T_{\mathbb Q},
\]
and the \emph{rational core head} $R_{\K,\mathbb Q}:=(\langle\K\rangle_{\mathbb Q}+J_{\mathbb Q})/J_{\mathbb Q}$.  Since $\mathbb Q$ is perfect, $J_{\mathbb Q}\otimes_{\mathbb Q}\mathbb C=J$ \cite[Chapter~2, \S5]{Lam91}.  Hence $R_{\K,\mathbb Q}\otimes_{\mathbb Q}\mathbb C\simeq R_{\K}$, $T_{\mathbb Q}\otimes_{\mathbb Q}\mathbb C=T$, and $\dim_{\mathbb Q}T_{\mathbb Q}=h$.  We fix $q_0\in Q$ and put
\[
x_q:=(\delta_q-\delta_{q_0})+T_{\mathbb Q}\in H_{\mathbb Q}\qquad(q\in Q).
\]
For a transformation $u$ in $M(\A)$ we have $x_qu=x_{qu}-x_{q_0u}$.

\begin{proposition}\label{prop:simple-central-global}
Let $e$ be a core idempotent with $Z(G_e)\ne1$.  Then $G_e\simeq C_p$ for a prime $p$, and $G_e$ acts regularly on $Qe$.  Put $E:=\mathbb Q(\zeta_p)$.  There is $d\ge1$ such that $R_{\K,\mathbb Q}\simeq\mathbb M_d(E)$ and $H_{\mathbb Q}\simeq E^d$ as an $R_{\K,\mathbb Q}$-module.  In particular $n-1=d(p-1)+h$.  Moreover the map $Q\to H_{\mathbb Q}$, $q\mapsto x_q$, is injective.
\end{proposition}
\begin{proof}
The first assertion follows from Proposition~\ref{prop:primitive-local-action} and Lemma~\ref{lem:center-structure-group}.  Put $F:=Qe$.
\emph{The corner.}  The proofs of Lemma~\ref{lem:simple-corner}, Proposition~\ref{prop:simple-core-head} and Lemma~\ref{lem:core-head-faithful} work over $\mathbb Q$ without change.  So $eR_{\mathbb Q}e$ is the image of $\mathbb QG_e$ in $\End_{\mathbb Q}(\Aug_{\mathbb Q}(F))$, the image $\bar e$ of $e$ is full in $R_{\K,\mathbb Q}$, $\bar eR_{\K,\mathbb Q}\bar e\simeq eR_{\mathbb Q}e$, and $T_{\mathbb Q}e=0$.  Since $G_e\simeq C_p$ acts regularly on $F$,
\[
\mathbb QF\simeq\mathbb QC_p\simeq\mathbb Q[x]/\bigl((x-1)\Phi_p(x)\bigr)\simeq\mathbb Q\times E,
\]
where the factor $\mathbb Q$ is the line spanned by the sum of the points of $F$.  Hence $\Aug_{\mathbb Q}(F)\simeq E$ and $eR_{\mathbb Q}e\simeq E$.

\emph{The rational core head.}  The algebra $R_{\K,\mathbb Q}$ is semisimple, as an ideal of $R_{\mathbb Q}/J_{\mathbb Q}$.  Since $\bar e$ is full, it is nonzero in every simple factor of $R_{\K,\mathbb Q}$, and its corner is the product of its corners in the factors.  This corner is the field $E$, so there is only one factor $\mathbb M_d(D)$, with $D$ a division algebra.  The corner of $\bar e$ in it is $\mathbb M_s(D)$, where $s$ is the $D$-rank of $\bar e$.  This is a field only if $s=1$, and then $D\simeq E$.  Thus $R_{\K,\mathbb Q}\simeq\mathbb M_d(E)$, and $\bar e$ has $E$-rank one.

\emph{The module $H_{\mathbb Q}$.}  As a faithful module over $\mathbb M_d(E)$, $H_{\mathbb Q}\simeq(E^d)^{\oplus a}$ with $a\ge1$, and then $H_{\mathbb Q}\bar e\simeq E^{\oplus a}$.  On the other hand $T_{\mathbb Q}e=0$, so $H_{\mathbb Q}e\simeq V_{\mathbb Q}e=\Aug_{\mathbb Q}(F)\simeq E$.  Hence $a=1$.  Comparing dimensions over $\mathbb Q$ gives $n-1-h=d(p-1)$.

\emph{Injectivity.}  Put $q\sim q'$ if $x_q=x_{q'}$, that is, if $\delta_q-\delta_{q'}\in T_{\mathbb Q}$.  This is a congruence of $\A$, because $T_{\mathbb Q}$ is $R_{\mathbb Q}$-invariant.  It is not universal: otherwise $V_{\mathbb Q}=T_{\mathbb Q}=V_{\mathbb Q}J_{\mathbb Q}$, and the nilpotence of $J_{\mathbb Q}$ gives $V_{\mathbb Q}=0$.  Since $\A$ is simple, $\sim$ is the equality.
\end{proof}

\begin{proposition}\label{prop:simple-central-metric}
Under the hypotheses of Proposition~\ref{prop:simple-central-global}, assume that $p\ge3$.  Then
\[
\rt(\A)\le d\min\{D(2,p,n),|\Lambda|\}\le\frac{n(n-1)^2}{p(p-1)^2}.
\]
Moreover, there is an absolute constant $C>0$ such that $|\Lambda|\le C(n^2/p^3+n/p)$.
\end{proposition}
\begin{proof}
\emph{The reset bound.}  By Proposition~\ref{prop:simple-central-global},
\[
R_{\K}\simeq R_{\K,\mathbb Q}\otimes_{\mathbb Q}\mathbb C\simeq\mathbb M_d(E\otimes_{\mathbb Q}\mathbb C)\simeq\prod_{\iota:E\hookrightarrow\mathbb C}\mathbb M_d(\mathbb C).
\]
Since $\bar e$ has $E$-rank one, it has rank one in each of these factors.  Thus $m_i=d$ and $d_i=1$ for every $i$.  The former rank is $r=|Qe|=p$, because $G_e$ acts regularly on $Qe$.  Proposition~\ref{prop:simple-dynamic-factor-killing} gives the first inequality.  The second follows from $d\le(n-1)/(p-1)$ and $D(2,p,n)\le n(n-1)/(p(p-1))$.

\emph{Points and lines.}  Let $X:=\{x_q:q\in Q\}\subseteq H_{\mathbb Q}\simeq E^d$.  By Proposition~\ref{prop:simple-central-global}, $|X|=n$.  For a core idempotent $f$ define
\[
\alpha_f:H_{\mathbb Q}\to H_{\mathbb Q},\qquad\alpha_f(x):=xf+x_{q_0f}.
\]
Since $x_qf=x_{qf}-x_{q_0f}$, we have $\alpha_f(x_q)=x_{qf}$.  Moreover $x_{q_0f}f=x_{q_0f}-x_{q_0f}=0$, so $\alpha_f$ is idempotent.  Its image is $L_f:=H_{\mathbb Q}f+x_{q_0f}$.  This is an affine $E$-line.  Indeed, $H_{\mathbb Q}f$ is stable under the centre $E$ of $R_{\K,\mathbb Q}\simeq\mathbb M_d(E)$, and $\dim_{\mathbb Q}H_{\mathbb Q}f=\dim_{\mathbb Q}\Aug_{\mathbb Q}(Qf)=p-1$ by Lemma~\ref{lem:core-head-faithful} over $\mathbb Q$.  As $\alpha_f$ is idempotent, $x_q\in L_f$ if and only if $\alpha_f(x_q)=x_q$, that is, $x_{qf}=x_q$.  By injectivity this means $qf=q$, that is, $q\in Qf$.  So
\[
L_f\cap X=\{x_q:q\in Qf\},\qquad |L_f\cap X|=p.
\]
Every element of $\Lambda$ is the image $Qf$ of a core idempotent $f$, because every nonzero $\mathcal L$-class of $\K$ contains an idempotent.  Distinct images give distinct lines, since the lines meet $X$ in different sets.  We obtain $|\Lambda|$ distinct affine $E$-lines in $E^d$, each containing exactly $p$ points of $X$.  Two distinct affine $E$-lines meet in at most one point, and $q\mapsto x_q$ is injective.  Hence two distinct elements of $\Lambda$ share at most one state, that is, $\Lambda$ is a packing of $p$-subsets of $Q$, and $|\Lambda|\le D(2,p,n)$.

\emph{Passing to $\mathbb C^2$.}  Fix an embedding $E\subseteq\mathbb C$, and send the $E$-line $a+Eb$ to the complex line $a+\mathbb Cb$.  If $c\in E^d$ lies on $a+\mathbb Cb$, then $c-a=\mu b$ with $\mu\in\mathbb C$.  Comparing a nonzero coordinate of $b$ shows $\mu\in E$, so $c\in a+Eb$.  Thus $(a+\mathbb Cb)\cap E^d=a+Eb$.  Hence distinct $E$-lines give distinct complex lines, and the incidences with $X$ do not change.  A generic linear map $\mathbb C^d\to\mathbb C^2$ is injective on $X$, maps each of these lines onto a line, and keeps the lines distinct.  We obtain $n$ points and $|\Lambda|$ lines in $\mathbb C^2$, each line containing at least $p$ of the points.

\emph{Incidence bound.}  By the complex Szemer\'edi--Trotter theorem \cite{Toth15}, there is an absolute constant $C_1$ such that $n$ points and $\ell$ lines in $\mathbb C^2$ have at most $C_1(n^{2/3}\ell^{2/3}+n+\ell)$ incidences.  With $\ell=|\Lambda|$ we get $p\ell\le C_1(n^{2/3}\ell^{2/3}+n+\ell)$, so one of the three terms is at least $p\ell/3$.  If $p\ell\le3C_1n^{2/3}\ell^{2/3}$, then $\ell\le27C_1^3n^2/p^3$.  If $p\ell\le3C_1n$, then $\ell\le3C_1n/p$.  If $p\le3C_1$, then $\ell\le D(2,p,n)\le n(n-1)/(p(p-1))\le2n^2/p^2\le6C_1n^2/p^3$, because $\Lambda$ is a packing.  The claim holds with $C:=\max\{27C_1^3,6C_1\}$.
\end{proof}

\begin{corollary}\label{cor:simple-central-first-layer}
Let $\A$ be a simple minimum-state counterexample satisfying the hypotheses of Proposition~\ref{prop:simple-central-global}, with $p\ge3$.  Then $d\ge p(p-1)$, and there is an absolute constant $c_0>0$ such that
\begin{equation}\label{eq:simple-central-p4}
n\ge c_0p^4,
\qquad
d\ge c_0p^3.
\end{equation}
\end{corollary}
\begin{proof}
Since $\A$ is a counterexample, $\rt(\A)>(n-1)^2$.  By Corollary~\ref{cor:simple-local-length} with $r=p$, we have $n>p(p-1)^2$.
\emph{The bound $d\ge p(p-1)$.}  By Proposition~\ref{prop:simple-central-metric},
\[
(n-1)^2<\rt(\A)\le d\,D(2,p,n)\le\frac{dn(n-1)}{p(p-1)}.
\]
Hence $d>p(p-1)(n-1)/n=p(p-1)-p(p-1)/n>p(p-1)-1$, because $n>p(p-1)$.

\emph{The bounds \eqref{eq:simple-central-p4}.}  Let $C$ be the constant of Proposition~\ref{prop:simple-central-metric}.  Since $n>p^2$, we have $n/p<n^2/p^3$, so $|\Lambda|\le2Cn^2/p^3$, and
\begin{equation}\label{eq:first-layer-main}
(n-1)^2<\rt(\A)\le d|\Lambda|\le\frac{2Cdn^2}{p^3}.
\end{equation}
By Proposition~\ref{prop:simple-central-global}, $d\le(n-1)/(p-1)$.  Substituting in \eqref{eq:first-layer-main} gives $(n-1)(p-1)<2Cn^2/p^3$.  Since $n\ge3$ and $p\ge3$, we have $(n-1)(p-1)\ge np/3$, hence $n>p^4/(6C)$.  Since $(n-1)/n\ge1/2$, \eqref{eq:first-layer-main} also gives $d>p^3/(8C)$.  Thus \eqref{eq:simple-central-p4} holds with $c_0:=1/(8C)$.
\end{proof}

\begin{corollary}\label{cor:simple-multiblock-eighty}
Let $\A$ be a simple minimum-state counterexample whose core head is not simple, and let $e$ be a core idempotent.  Then either $\rt(\A)\le n(n-1)^2/80$, or $G_e\simeq C_3$.  In the second case $R_{\K,\mathbb Q}\simeq\mathbb M_d(\mathbb Q(\zeta_3))$, $H_{\mathbb Q}\simeq\mathbb Q(\zeta_3)^d$, $n-1=2d+h$ and $d\ge6$.
\end{corollary}
\begin{proof}
By Theorem~\ref{thm:primitive-residual-cores} and Lemma~\ref{lem:center-structure-group}, either $Z(G_e)=1$, or $G_e\simeq C_p$ acts regularly on $Qe$.  In the first case we apply Corollary~\ref{cor:simple-centerfree-bound}.  In the second case $p\ne2$, because a regular action on two points is $2$-transitive, and then $R_{\K}$ would be simple by Corollary~\ref{cor:simple-local-global-factors}.  If $p\ge5$, then $r=p$ and $p(p-1)^2\ge80$, so Theorem~\ref{thm:simple-former-rank-bound} gives the bound.  If $p=3$, the assertions follow from Proposition~\ref{prop:simple-central-global} and Corollary~\ref{cor:simple-central-first-layer}.
\end{proof}

\subsection{A quasi-simple family with nontrivial local group}

\begin{example}\label{ex:balanced-cuts}
Let $b\ge4$ be even and let $s\ge2$.  Put $X:=\{1,\ldots,b\}$, $Y:=\{1,\ldots,s\}$, $Q:=X\times Y$ and $C_y:=X\times\{y\}$.  Let $\sigma$ be the equivalence relation whose classes are the sets $C_y$, and let $H:=\Sym(X)\wr\Sym(Y)$ act on $Q$ in its natural imprimitive action.  A set $D\subseteq Q$ is \emph{balanced} if $|D\cap C_y|=b/2$ for every $y\in Y$.  For a balanced set $D$ and distinct points $a,c$ of one class $C_z$, let $t_{D;a,c}$ be the map sending $D$ to $a$ and $Q\setminus D$ to $c$.  Fix one such map $t_0=t_{D_0;a_0,c_0}$, and let $\A_{b,s}$ be the automaton on $Q$ whose alphabet consists of the elements of $H$ and $t_0$.  Then $\A_{b,s}$ is strongly connected, synchronizing and quasi-simple, hence semisimple by Proposition~\ref{prop:background}(i).  With $n=bs$ we have $R(\A_{b,s})\simeq\mathbb M_{n-s}(\mathbb C)\times\mathbb M_{s-1}(\mathbb C)$.  The unique nonzero $0$-minimal ideal of $\A_{b,s}^\star$ has rank $2$ and local groups $C_2$.  In particular, a quasi-simple synchronizing automaton need not have simple algebra.
\end{example}
\begin{proof}
\emph{The transition monoid.}  Let $\mathcal K$ be the set of all maps $t_{D;a,c}$, and let $\mathcal C$ be the set of constant maps.  The group $H$ preserves balanced sets, and a direct computation gives $H\mathcal K,\mathcal KH\subseteq\mathcal K$ and $\mathcal K^2\subseteq\mathcal K\cup\mathcal C$.  The group $H$ is transitive on balanced sets and on ordered pairs of distinct points of one class, so $Ht_0H=\mathcal K$.  Since $b/2\ge2$, there is $g\in H$ with $a_0g,c_0g\in D_0$, and then $t_0gt_0$ is constant.  Hence $M(\A_{b,s})=H\mathbin{\dot\cup}\mathcal K\mathbin{\dot\cup}\mathcal C$.  The automaton is strongly connected because $H$ is transitive, and it is synchronizing.

\emph{Congruences.}  Every congruence is $H$-invariant.  The only $H$-invariant equivalence relations are $\Delta_Q$, $\sigma$ and $\nabla_Q$, because $H$ is $2$-transitive on each class $C_y$ and transitive on the pairs of points in distinct classes.  The relation $\sigma$ is also preserved by $\mathcal K$, so $\Cong(\A_{b,s})=\{\Delta_Q,\sigma,\nabla_Q\}$.  No element of $H$ is constant on a $\sigma$-class.  Every element of $\mathcal K$ maps each class $C_y$ onto its two-point image, because a balanced set and its complement both meet $C_y$.  Hence $I(\sigma)=\mathcal C=\Syn(\A_{b,s})$, and the automaton is quasi-simple.

\emph{The algebra.}  Put $U:=\bigoplus_y\Aug_{\mathbb C}(C_y)$, and let $W$ be the space of vectors $\sum_y\alpha_y\sum_x\delta_{(x,y)}$ with $\sum_y\alpha_y=0$.  Then $V=U\oplus W$, $\dim U=n-s$ and $\dim W=s-1$.  For $v=\sum_qv_q\delta_q\in V$ we have
\[
vt_{D;a,c}=\Bigl(\sum_{q\in D}v_q\Bigr)(\delta_a-\delta_c).
\]
This vanishes on $W$, because $D$ is balanced.  The vectors $\delta_a-\delta_c$ span $U$.  The functionals $v\mapsto\sum_{q\in D}v_q$ span $U^*$, since exchanging two points of one class in $D$ changes the functional by a difference of two coordinates.  Thus $\langle\mathcal K\rangle_{\mathbb C}=\End_{\mathbb C}(U)\oplus0$.  The group $H$ acts on $W$ through the irreducible standard representation of $\Sym(Y)$, so its span on $W$ is $\End_{\mathbb C}(W)$.  Hence $R(\A_{b,s})=\End_{\mathbb C}(U)\oplus\End_{\mathbb C}(W)$.

\emph{The $0$-minimal ideal.}  In the Rees quotient by $\mathcal C$, the set $\mathcal K\cup\{0\}$ is the unique nonzero $0$-minimal ideal.  Its $\mathcal R$-classes are indexed by the balanced bipartitions $\{D,Q\setminus D\}$, and its $\mathcal L$-classes by the two-element subsets of the classes $C_y$.  Each nonzero $\mathcal H$-class consists of the two maps with the same kernel and the same image.  The sandwich matrix has no zero row or column.  Hence the ideal is completely $0$-simple, with local groups $C_2$ and rank $2$.
\end{proof}

\section{Cubic bounds and reduction}\label{sec:cubic}

In this section we prove Theorem~D.  Fix $c'>\max\{c_{\mathcal E_2},1/8\}$.  We show that every strongly connected synchronizing automaton satisfies $\rt(\A)\le f(n)$, where $f(n)=c'n^3+Cn^{5/2}$ for a suitable constant $C$.  We argue by contradiction on a counterexample with the minimum number of states.  The reduction of \cite{RV25} was written for the bound $(n-1)^2$, but it only uses three inequalities on the bound; we state them in Subsection~\ref{ssec:hereditariness-induction} and check that $f$ satisfies them.  Then a minimum-state counterexample is simple, quasi-simple or radical, as in Lemma~\ref{lem:minimum-counterexample-residual}.

In the simple case we apply Theorem~\ref{thm:simple-former-rank-bound} if the former rank is at least three, Theorem~\ref{thm:trivial-unique-core} if it is two and the local groups are trivial, and the choice of $c'$ in the remaining case, that is, for automata in $\mathcal E_2$.  In the quasi-simple and in the radical case, a reset word of the monolith quotient maps $Q$ into one class of the monolith, and Proposition~\ref{prop:fibre-dynamic-descent} completes the synchronization inside this class.  In the radical case this only gives a word in the radical, and a final suffix of small rank is needed.  Lemma~\ref{lem:uniform-fibre-budget} shows that the total length stays below $f(n)$; this is where the constant $1/8$ comes from.

\subsection{The hereditariness induction}\label{ssec:hereditariness-induction}

The following proposition is the induction of \cite[Theorems~7.4 and~7.19]{RV25}, written for an arbitrary increasing bound $f$ and with the monolith in place of the radical congruence.  Inequality \eqref{eq:H1} controls congruences with a class of size one, \eqref{eq:H2} congruences with a class of size two, and \eqref{eq:H3} the remaining cases, in which the product of at most two reset words of quotients with at most $n/3$ states resets $\A$.

\begin{proposition}\label{prop:functional-hereditariness}
Let $f:\mathbb N\to\mathbb R_{\ge0}$ be increasing and let $n_*\ge3$.  Assume that every strongly connected synchronizing automaton with fewer than $n_*$ states has reset threshold at most $f$ of its number of states, and that for every $n\ge n_*$
\begin{align}
f(n-1)+n&\le f(n),\label{eq:H1}\\
f(\lceil n/2\rceil)+\binom n2+n&\le f(n),\label{eq:H2}\\
2f(\lceil n/3\rceil)&\le f(n).\label{eq:H3}
\end{align}
Let $\A$ be a strongly connected synchronizing automaton with $\rt(\A)>f(n)$ and with the minimum number of states.  Then every class of every nontrivial congruence of $\A$ has at least three elements, and $\A$ is simple, quasi-simple or radical.
\end{proposition}
\begin{proof}
We have $n\ge n_*$.  For $\theta\in\Cong(\A)$ with $\theta\ne\Delta_Q$, the quotient $\A/\theta$ is strongly connected and has fewer states, so $\rt(\A/\theta)\le f(|Q/\theta|)$.
\emph{Small classes.}  Let $\theta\ne\Delta_Q$ be a congruence with a class $C$ of size one.  A reset word of $\A/\theta$, followed by a path of length at most $n-2$ in $\A/\theta$ to the class $C$, resets $\A$.  Its length is at most $f(n-1)+n-2<f(n)$ by \eqref{eq:H1}, a contradiction.  Assume now that $\theta$ has no class of size one, but a class $C$ of size two.  Then $|Q/\theta|\le n/2$.  A reset word of $\A/\theta$, followed by a path of length at most $n$ to $C$ and by a word of length at most $\binom n2$ merging the two states of $C$, resets $\A$.  Its length is at most $f(\lceil n/2\rceil)+n+\binom n2\le f(n)$ by \eqref{eq:H2}, a contradiction.  Hence every class of $\theta$ has at least three elements, and $|Q/\theta|\le n/3$.

\emph{The monolith.}  Assume that $\A$ is not simple.  If $\Cong(\A)$ had two distinct atoms $\alpha,\beta$, then, as in the proof of Lemma~\ref{lem:minimum-counterexample-residual}, the product of reset words of $\A/\alpha$ and $\A/\beta$ would reset $\A$, and $\rt(\A)\le2f(\lceil n/3\rceil)\le f(n)$ by \eqref{eq:H3}, a contradiction.  So $\A$ has a unique atom, which is the monolith $\sigma$.

\emph{The three classes.}  If $\A$ is semisimple but not quasi-simple, then $\Syn(\A/\sigma)=\Syn(\A)$ by \cite[Proposition~7.8]{RV25}, and $\rt(\A)\le f(\lceil n/3\rceil)\le f(n)$, a contradiction.  If $\A$ is not semisimple and not radical, then $\Rad(\A/\sigma)=\Rad(\A)$, and the proof of Lemma~\ref{lem:minimum-counterexample-residual} shows that $u^2$ is reset for every reset word $u$ of $\A/\sigma$.  This gives $\rt(\A)\le2f(\lceil n/3\rceil)\le f(n)$, a contradiction.
\end{proof}

We use it with the following functions.

\begin{lemma}\label{lem:envelope}
For every $c'>0$ there is $n_1=n_1(c')\ge3$ such that, for every $C\ge1$, the function $f(n)=c'n^3+Cn^{5/2}$ satisfies \eqref{eq:H1}--\eqref{eq:H3} for every $n\ge n_1$.
\end{lemma}
\begin{proof}
Write $f=g+Ck$ with $g(n)=c'n^3$ and $k(n)=n^{5/2}$.  Both functions are increasing, so the term $Ck$ can only help in \eqref{eq:H1} and \eqref{eq:H2}.  We have
\[
g(n)-g(n-1)=c'(3n^2-3n+1)\ge c'n^2,
\qquad
g(n)-g(\lceil n/2\rceil)\ge c'\Bigl(n^3-\frac{(n+1)^3}8\Bigr)\ge\frac{c'n^3}2
\]
for $n\ge2$.  The right-hand sides are at least $n$ and $\binom n2+n$, respectively, for $n$ large in terms of $c'$.  For \eqref{eq:H3}, put $m:=\lceil n/3\rceil\le(n+2)/3$.  For $n\ge2$ we have $(n+2)/(3n)\le2/3$, and therefore
\[
g(n)-2g(m)\ge c'n^3\Bigl(1-2\cdot\frac8{27}\Bigr)\ge0,
\qquad
k(n)-2k(m)\ge n^{5/2}\Bigl(1-2\Bigl(\frac23\Bigr)^{5/2}\Bigr)\ge0.
\]
Hence $f(n)-2f(m)\ge0$ for every $C\ge0$.
\end{proof}

\subsection{Synchronizing inside a class of the monolith}

In this subsection we work in the setting of Section~\ref{sec:primitivecores}, and we use the number $P_\tau$ of pairs of distinct $\tau$-equivalent states from Section~\ref{sec:simple-metric}.  For a transformation $y$ we write $\rk(y)=|Qy|$ as before.

\begin{proposition}\label{prop:fibre-dynamic-descent}
Assume that $J_\tau$ contains a unique nonzero $0$-minimal ideal $\K$ of $S$, and that $\K$ is completely $0$-simple.  Then every $y\in J_\tau\setminus\{0\}$ is annihilated in $S$ by a word of length at most $(\rk(y)-1)P_\tau$.
\end{proposition}
\begin{proof}
Let $e\in\K$ be a nonzero idempotent and $p\ne q$ two points of $Qe$.  Then $\delta_p-\delta_q\in U_\tau$, because $Qe$ lies in one $\tau$-class, and $(\delta_p-\delta_q)e=\delta_p-\delta_q\ne0$, so $\K$ does not act nilpotently on the $S$-module $U_\tau$.  Hence some simple composition factor $X$ of $U_\tau$ is not annihilated by $\K$.  Let $\phi:S\to\End_{\mathbb C}(X)\simeq\mathbb M_m(\mathbb C)$ be the action on $X$.  By Burnside's theorem the image of $\phi$ spans $\mathbb M_m(\mathbb C)$.  The span of $\phi(\K)$ is a nonzero ideal of $\mathbb M_m(\mathbb C)$, so it is $\mathbb M_m(\mathbb C)$.  Let $y\in J_\tau\setminus\{0\}$.  The ideal of $S$ generated by $y$ is nonzero and contained in $J_\tau$, so it contains $\K$, and hence $\phi(y)\ne0$.
By Lemma~\ref{lem:simple-core-packing}, every nonzero element of $\K$ is annihilated by a word of length at most $D_\tau\le P_\tau$.  Lemma~\ref{lem:rank-descent} gives, for $y\in J_\tau$, a word of length at most $\rank\phi(y)\,P_\tau$ annihilating $y$.  Finally, $\rank\phi(y)$ is at most the rank of $y$ on $U_\tau\le V$, and $y$ has rank $\rk(y)-1$ on $V$, because $Vy=\Aug_{\mathbb C}(Qy)$.
\end{proof}

For a congruence $\sigma$ we write $b_\sigma$ for the minimum size of a $\sigma$-class.

\begin{lemma}\label{lem:fibre-step}
Let $\A$ be a strongly connected synchronizing automaton with $n$ states.  Assume that $\A$ is quasi-simple or radical, with monolith $\sigma$, and put $s:=|Q/\sigma|$ and $b:=b_\sigma$.  If $\A$ is quasi-simple, then
\[
\rt(\A)\le\rt(\A/\sigma)+(s-1)+(b-1)P_\sigma.
\]
If $\A$ is radical, then
\[
\rt(\A)\le\rt(\A/\sigma)+(s-1)+(b-1)P_\sigma+\tfrac12n^{5/2}.
\]
\end{lemma}
\begin{proof}
Let $\tau=\sigma$, $N$ and $S$ be as in \eqref{eq:residual-data}.  By Lemma~\ref{lem:residual-annihilator} we are in the setting of Section~\ref{sec:primitivecores}.
\emph{A word with small image.}  Let $u_0$ be a shortest reset word of $\A/\sigma$.  Following $u_0$ by a path of length at most $s-1$ in $\A/\sigma$, we obtain a word $u\in\Syn(\A/\sigma)$ with $|u|\le\rt(\A/\sigma)+s-1$ such that $Qu$ lies in a $\sigma$-class of size $b$.  In particular $\rk(u)\le b$.

\emph{Descent in the fibre.}  We find a word $z$ with $uz\in N$ and $|z|\le(b-1)P_\sigma$.  If $u\in N$, we take $z$ empty.  Otherwise the class $y$ of $u$ in $S$ is a nonzero element of $J_\sigma$.  In the quasi-simple case, $J_\sigma$ is then a nonzero ideal of $\A^\star$.  It contains the unique nonzero $0$-minimal ideal of $\A^\star$, which is completely $0$-simple because $\A$ is semisimple (Proposition~\ref{prop:background}(i)--(ii)).  In the radical case, Lemma~\ref{lem:radical-core} gives the same conclusion.  Proposition~\ref{prop:fibre-dynamic-descent} gives $z$ with $yz=0$ in $S$ and $|z|\le(\rk(u)-1)P_\sigma\le(b-1)P_\sigma$.

\emph{Conclusion.}  If $\A$ is quasi-simple, then $N=\Syn(\A)$, so $uz$ is a reset word, and the first bound follows.  Assume that $\A$ is radical, and put $w:=uz$.  Then $w\in N\subseteq I(\sigma)$, so $w$ is constant on each $\sigma$-class, and $\rk(w)\le s$.  Moreover $\rk(w)\le\rk(u)\le b$.  Every $\sigma$-class has at least $b$ elements, so $sb\le n$, and $\rk(w)\le\min\{s,b\}\le\sqrt n$.  Two distinct states can be merged by a word of length at most $\binom n2$.  Merging at most $\sqrt n-1$ pairs one after the other, we extend $w$ to a reset word.  The extension has length at most $(\sqrt n-1)\binom n2\le\tfrac12n^{5/2}$.
\end{proof}

\begin{lemma}\label{lem:uniform-fibre-budget}
Let $c'>1/8$.  There is $n_0=n_0(c')$ with the following property.  Let $C\ge1$, $f(x):=c'x^3+Cx^{5/2}$ and $n\ge n_0$.  Let $c_1,\dots,c_s$ be integers with $s\ge2$, $c_1+\dots+c_s=n$ and $b:=\min_jc_j\ge2$, and put $P:=\sum_j\binom{c_j}2$.  Then
\begin{equation}\label{eq:uniform-fibre-budget}
f(s)+s+(b-1)P+\tfrac12n^{5/2}<f(n).
\end{equation}
\end{lemma}
\begin{proof}
Since every $c_j$ is at least $b\ge2$, we have $sb\le n$, so $s\le n/b\le n/2$ and $b\le n/2$.  Put $\varepsilon:=c'-1/8>0$, and fix an integer $B_0\ge2$ with $c'/B_0^3<\varepsilon/2$.
\emph{Step 1: $(b-1)P\le n^3/8$.}  Since $\binom{x+y}2\ge\binom x2+\binom y2$, merging all classes except one of size $b$ does not decrease $P$.  Hence
\[
(b-1)P\le b\Bigl(\binom b2+\binom{n-b}2\Bigr)\le\frac b2\bigl(b^2+(n-b)^2\bigr)=n^3\psi(b/n),
\qquad
\psi(\beta):=\frac\beta2\bigl(\beta^2+(1-\beta)^2\bigr).
\]
We have $\psi'(\beta)=\frac12(6\beta^2-4\beta+1)>0$, since the discriminant $16-24$ is negative.  So $\psi$ is increasing, and $\psi(b/n)\le\psi(1/2)=1/8$.

\emph{Step 2: the cubic terms.}  We show that
\begin{equation}\label{eq:budget-cubic}
c's^3+(b-1)P\le\gamma n^3+B_0n^2,
\qquad
\gamma:=\max\{c'-\varepsilon/2,\ c'/8\}<c'.
\end{equation}
If $b\ge B_0$, then $s\le n/B_0$, so $c's^3\le c'n^3/B_0^3<\varepsilon n^3/2$.  With Step~1, the left-hand side of \eqref{eq:budget-cubic} is at most $(1/8+\varepsilon/2)n^3=(c'-\varepsilon/2)n^3$.  If $b<B_0$, then $(b-1)P\le B_0\binom n2\le B_0n^2$, and $c's^3\le c'n^3/8$ because $s\le n/2$.

\emph{Step 3: conclusion.}  Since $s\le n/2$ and $C\ge1$,
\[
Cn^{5/2}-Cs^{5/2}\ge C(1-2^{-5/2})n^{5/2}\ge\tfrac12n^{5/2}.
\]
Together with \eqref{eq:budget-cubic} and $s\le n$, this gives
\[
f(n)-\Bigl(f(s)+s+(b-1)P+\tfrac12n^{5/2}\Bigr)\ge(c'-\gamma)n^3-B_0n^2-n.
\]
The right-hand side is positive for $n$ larger than a bound depending only on $c'$.
\end{proof}

\subsection{Reduction to the rank-two class}

The next lemma removes the assumption of strong connectivity.

\begin{lemma}\label{lem:sink-reduction}
Let $\A$ be a synchronizing automaton with $n$ states.  Then $\A$ has a unique sink strongly connected component $Q_0$, the restriction $\A_0$ of $\A$ to $Q_0$ is strongly connected and synchronizing, and $\rt(\A)\le\rt(\A_0)+n(n-1)$.
\end{lemma}
\begin{proof}
A reset word maps $Q$ to a state lying in every sink component, so the sink component $Q_0$ is unique.  It is invariant under all letters, so $\A_0$ is an automaton, and a reset word of $\A$ resets $\A_0$.  Let $I\subseteq Q$ be a set with $I\not\subseteq Q_0$.  For a state $x\in I\setminus Q_0$, there is a word $v$ of length at most $n-1$ with $xv\in Q_0$.  Since $Q_0$ is invariant, $|Iv\setminus Q_0|\le|I\setminus Q_0|-1$.  Starting from $I=Q$, at most $n$ such words send $Q$ into $Q_0$, and a reset word of $\A_0$ concludes.
\end{proof}

\begin{theorem}\label{thm:cubic-rank-two-reduction}
Let $c_{\rm all}$ be the asymptotic cubic coefficient for synchronizing automata, and let $c_{\mathcal E_2}$ be the corresponding coefficient for the class $\mathcal E_2$ of Definition~\ref{def:E2}.  Then $c_{\rm all}\le\max\{c_{\mathcal E_2},1/8\}$.
\end{theorem}
\begin{proof}
Fix $c'>\max\{c_{\mathcal E_2},1/8\}$.  By the definition of $c_{\mathcal E_2}$ and by Lemmas~\ref{lem:envelope} and~\ref{lem:uniform-fibre-budget}, there is $n_*\ge\max\{n_0(c'),n_1(c')\}$ such that, for every $n\ge n_*$, every $n$-state automaton in $\mathcal E_2$ has reset threshold at most $c'n^3$, and $(n-1)^2\le c'n^3$.  Choose $C\ge1$ such that $f(n):=c'n^3+Cn^{5/2}$ bounds the reset threshold of every synchronizing automaton with fewer than $n_*$ states.  This is possible, because a synchronizing automaton with $n$ states has a reset word of length at most $(n^3-n)/6$ \cite{Frankl82,Pin83}.
We claim that $\rt(\A)\le f(n)$ for every strongly connected synchronizing automaton $\A$ with $n$ states.  Otherwise, let $\A$ be a counterexample with the minimum number of states.  Then $n\ge n_*$.  By Lemma~\ref{lem:envelope} and Proposition~\ref{prop:functional-hereditariness}, $\A$ is simple, quasi-simple or radical, and every class of a nontrivial congruence of $\A$ has at least three elements.

\emph{The simple case.}  Let $r$ be the former rank of $\A$.  If $r\ge3$, Theorem~\ref{thm:simple-former-rank-bound} gives $\rt(\A)\le n(n-1)^2/12<c'n^3$.  If $r=2$, the residual local groups are trivial or $C_2$ by Corollary~\ref{cor:simple-rank-two-head}.  If they are trivial, Theorem~\ref{thm:trivial-unique-core} gives $\rt(\A)\le(n-1)^2\le c'n^3$.  If they are $C_2$, then $\A\in\mathcal E_2$, and $\rt(\A)\le c'n^3$ by the choice of $n_*$.  In all cases $\rt(\A)\le f(n)$, a contradiction.

\emph{The quasi-simple and the radical case.}  Let $\sigma$ be the monolith, let $c_1,\dots,c_s$ be the sizes of its classes, $b:=\min_jc_j$ and $P:=\sum_j\binom{c_j}2=P_\sigma$.  Since $\A$ is not simple, $\sigma\ne\nabla_Q$ and $s\ge2$.  We also have $b\ge3$.  The quotient $\A/\sigma$ is strongly connected with $s<n$ states, so $\rt(\A/\sigma)\le f(s)$.  By Lemmas~\ref{lem:fibre-step} and~\ref{lem:uniform-fibre-budget},
\[
\rt(\A)\le f(s)+(s-1)+(b-1)P+\tfrac12n^{5/2}<f(n),
\]
a contradiction.  This proves the claim.

By Lemma~\ref{lem:sink-reduction}, every synchronizing automaton with $n$ states satisfies $\rt(\A)\le f(n)+n(n-1)$.  Hence $c_{\rm all}\le c'$.  Since $c'>\max\{c_{\mathcal E_2},1/8\}$ was arbitrary, the theorem follows.
\end{proof}

\section{What remains for minimum-state counterexamples}\label{sec:conclusion}

Theorem~\ref{thm:cubic-rank-two-reduction} reduces every cubic coefficient above $1/8$ to the class $\mathcal E_2$.  For the quadratic \v{C}ern\'y bound, a minimum-state counterexample may still be simple, quasi-simple or radical.  We summarize what we know in each case.

\paragraph{Simple minimum-state counterexamples.}
By Theorem~\ref{thm:primitive-residual-cores}, the residual local groups are nontrivial and act primitively.  By Corollary~\ref{cor:simple-local-length}, $n>r(r-1)^2$, where $r$ is the former rank.  If the core head is not simple, then Corollary~\ref{cor:simple-multiblock-eighty} gives $\rt(\A)\le n(n-1)^2/80$, unless the residual local groups are isomorphic to $C_3$.  If the residual local groups are isomorphic to $C_p$ with $p\ge3$, then $n\ge c_0p^4$ by Corollary~\ref{cor:simple-central-first-layer}.  If the synchronized algebra is simple, then $\A$ is irreducible by Corollary~\ref{cor:simplealg-refinement}.  This leaves the following question.

\begin{question}\label{q:simplealg-open}
Assume that the \v{C}ern\'y conjecture is false, and let $\A$ be a counterexample with the minimum number of states.  If $\A$ is simple, must it be irreducible?
\end{question}

Equivalently, one asks whether $\operatorname{Jac}(R(\A))=0$ and $R_{\K}$ is simple: by Proposition~\ref{prop:simple-core-head}(iii) and Corollary~\ref{cor:simple-simplealg-fullmatrix} these two conditions give $R(\A)=\End_{\mathbb C}(V)$, and the converse is clear.  Lemma~\ref{ex:simple-nonsimple-algebra-cyclic} shows that the vanishing of the Jacobson radical alone is not enough.

\paragraph{Quasi-simple and radical minimum-state counterexamples.}
After a reset word of $\A/\sigma$, where $\sigma$ is the monolith, it remains to synchronize inside one $\sigma$-class.  Lemma~\ref{lem:fibre-step} does this with a cubic number of letters, but it gives no quadratic estimate when the local groups are nontrivial, as in Examples~\ref{ex:radical-nontrivial-core} and~\ref{ex:balanced-cuts}.  In the radical case, annihilating the residual core only gives a word in $\Rad(\A)$, and a further suffix of length $O(n^{5/2})$ is needed.  The quadratic bound in either case requires a shorter way to complete the synchronization after the quotient has been reset.

\section*{Acknowledgments}
The first author is a member of the INdAM group GNSAGA. The second author is supported by national funds through the FCT – Fundação para a Ciência e a Tecnologia, I.P., under the scope of the projects UID/00297/2025 (\url{https://doi.org/10.54499/UID/00297/2025}), UID/PRR/00297/2025 (\url{https://doi.org/10.54499/UID/PRR/00297/2025}), and UID/PRR2/00297/2025 (\url{https://doi.org/10.54499/UID/PRR2/00297/2025}) (Center for Mathematics and Applications – NOVA Math). 

\bibliographystyle{plain}
\bibliography{biblio}

\end{document}